\documentclass[12pt,reqno]{amsart}
\usepackage{amsmath,amssymb,latexsym,esint,cite,mathrsfs}
\usepackage{verbatim,wasysym}
\usepackage[left=2.4cm,right=2.4cm,top=3cm,bottom=3cm]{geometry}
\makeatletter \@addtoreset{equation}{section} \makeatother

\usepackage{graphicx}
\usepackage{subfigure}
\usepackage{graphicx,epic,eepic}
\usepackage{color,enumitem,graphicx}
\usepackage[colorlinks=true,urlcolor=blue,
citecolor=red,linkcolor=blue,linktocpage,pdfpagelabels,
bookmarksnumbered,bookmarksopen]{hyperref}

\numberwithin{equation}{section}
\newtheorem{theorem}{Theorem}[section]
\newtheorem{lemma}[theorem]{Lemma}

\newtheorem{proposition}[theorem]{Proposition}

\newtheorem{remark}[theorem]{Remark}
\numberwithin{equation}{section}
\allowdisplaybreaks
\begin{document}
\title[Fractional Nonlocal Sobolev-type inequality]
{Attainment of the sharp stability constant for fractional nonlocal Sobolev inequalities}

\author[X. Tian]{Xingliang Tian}
\address{\noindent Xingliang Tian  \newline
School of Mathematical Sciences \& Geomathematics Key Laboratory of Sichuan Province, Chengdu University of Technology, Chengdu 610059, Sichuan, People's Republic of China}\email{xltian@cdut.edu.cn}
\allowdisplaybreaks
\begin{abstract}
We study the sharp quadratic stability constant for the fractional nonlocal Sobolev inequality in dimensions $N\ge2$, with $0<s<N/2$ and $0<\alpha<N$. We establish strict spectral and two-peak upper bounds and prove attainment outside the extremal manifold. The spectral estimate includes the vanishing cubic variation, and a refined compactness estimate handles the subquadratic regime. The sharp constant strictly improves the classical fractional Sobolev stability constant.
\end{abstract}
\maketitle
\section{Introduction}\label{sectir}\label{sectid}
\subsection{Motivation}
    The classical fractional Sobolev inequality states that
    \begin{equation}\label{FSI}
    \|(-\Delta)^{\frac{s}{2}} u\|^2_2
    \geq \mathcal{S}_0\|u\|^2_{2^*},\quad \mbox{for all}\ u\in \dot{H}^s(\mathbb{R}^N),
    \end{equation}
    where $N\geq 1$, $s\in (0,\frac{N}{2})$, $2^*=\frac{2N}{N-2s}$, and the homogeneous Sobolev space $\dot{H}^s(\mathbb{R}^N)$ is the space of all tempered distributions $u$ such that
    \begin{equation*}
    \mathcal{F}u\in L^1_{\mathrm{loc}}(\mathbb{R}^N)\quad \mbox{and}\quad \|u\|^2_{\dot{H}^s(\mathbb{R}^N)}
    =\|(-\Delta)^{\frac{s}{2}} u\|^2_{2}
    =\int_{\mathbb{R}^N}|(-\Delta)^{\frac{s}{2}} u|^2\mathrm{d}x
    =\int_{\mathbb{R}^N}u(-\Delta)^su\mathrm{d}x.
    \end{equation*}
    Here, $\mathcal{F}((-\Delta)^su)(\xi):=|\xi|^{2s}\mathcal{F}u(\xi)$, and $\mathcal{F}u$ denotes the (distributional) Fourier transform of $u$, see \cite{CFW13} for details.
    In \cite{Lieb83}, Lieb determined the sharp constant and identified that the extremal functions of \eqref{FSI} are functions (so-called Talenti bubble \cite{Ta76})  $cU_{\lambda,z}$ for all $c\in\mathbb{R}$, $\lambda>0$ and $z\in \mathbb{R}$, where $U_{\lambda,z}(x)=\lambda^{\frac{N-2s}{2}}U(\lambda(x-z))$ with
    \begin{equation*}
    U(x)=2^{\frac{N-2s}{2}}\left(\frac{\Gamma\left(\frac{N+2s}{2}\right)}
    {\Gamma\left(\frac{N-2s}{2}\right)}
    \right)^{\frac{N-2s}{4s}}
    \left(1+|x|^2\right)^{-\frac{N-2s}{2}}
    \end{equation*}
    is the unique (up to scalings and translations) solution of its Euler-Lagrange equation
    \begin{equation}\label{ele2*}
    (-\Delta)^s u=u^{2^*-1},\quad u>0 \quad \mbox{in}\ \mathbb{R}^N,\quad u\in \dot{H}^s(\mathbb{R}^N),
    \end{equation}
    see \cite{CLO06} for details.
    Therefore, the sharp Sobolev constant is
    \begin{equation}\label{scs0}
    \mathcal{S}_0=2^{2s}\pi^s\frac{\Gamma\left(\frac{N+2s}{2}\right)}
    {\Gamma\left(\frac{N-2s}{2}\right)}
    \left(\frac{\Gamma\left(\frac{N}{2}\right)}
    {\Gamma\left(N\right)}\right)^{\frac{2s}{N}}.
    \end{equation}
    Let us denote
    \begin{equation*}
    \mathcal{M}:=\{cU_{\lambda,z}: c\in\mathbb{R}, \lambda>0, z\in\mathbb{R}^N\}
    \end{equation*}
    be the set of extremal functions.
    An equivalent formulation of inequality \eqref{FSI} is known as the (diagonal) Hardy-Littlewood-Sobolev (HLS for short) inequality in asserts that for all $u\in L^r(\mathbb{R}^N)$ and $v\in L^t(\mathbb{R}^N)$,
    \begin{equation}\label{hlsi}
    \int_{\mathbb{R}^N}
    \int_{\mathbb{R}^N}\frac{u(y)v(x)}{|x-y|^\alpha}
    \mathrm{d}y\mathrm{d}x\leq C(N,r,t,\alpha)\|u\|_r\|v\|_t,
    \end{equation}
    where $0<\alpha<N$, $1<r,t<\infty$ and $\frac{1}{r}+\frac{1}{t}+\frac{\alpha}{N}=2$.
    In the general diagonal case $t=r=\frac{2N}{2N-\alpha}$, Lieb \cite{Lieb83} classfied the extremal functions for the HLS and determined the sharp constant:
    \begin{equation}\label{defhlsbc}
    C(N,r,t,\alpha)=\mathcal{C}_{\mathrm{HLS}}
    :=\frac{\Gamma\left(\frac{N-\alpha}{2}\right)\pi^{\frac{\alpha}{2}}}
    {\Gamma\left(\frac{2N-\alpha}{2}\right)}
    \left(\frac{\Gamma(N)}{\Gamma\left(\frac{N}{2}\right)}
    \right)^{\frac{N-\alpha}{N}},
    \end{equation}
    and there is equality in (\ref{hlsi}) if and only if $u\equiv (const.) v$ and
    \begin{equation*}
    v(x)=A(1+\lambda^2|x-z|^2)^{-\frac{2N-\alpha}{2}}
    \end{equation*}
    for some $A\in \mathbb{R}$, $\lambda\in \mathbb{R}\backslash\{0\}$ and $z\in \mathbb{R}^N$.

    For the special case $s=1$, that is, the classical first-order Sobolev inequality, Brezis and Lieb \cite{BL85} posed the famous question of whether a remainder term, proportional to the quadratic distance of the function to the manifold $\mathcal{M}$. Bianchi and Egnell \cite{BE91} answered this question affirmatively, then this result was later extended to the second-order case \cite{LW00} and arbitrary integer higher-order cases \cite{BWW03}. Chen, Frank and Weth \cite{CFW13} established the stability of the fractional Sobolev inequality \eqref{FSI}, i.e.,
    \begin{equation*}
    \|(-\Delta)^{\frac{s}{2}}  u\|^2_{2}
    -\mathcal{S}_0\|u\|^2_{2^*}
    \geq c_{\mathrm{BE}} \mathrm{dist}(u,\mathcal{M})^2,\quad \mbox{for all}\ u\in \dot{H}^s(\mathbb{R}^N).
    \end{equation*}
    where $\mathrm{dist}(u,\mathcal{M}):=
    \inf_{v\in \mathcal{M}}\|(-\Delta)^{\frac{s}{2}}  (u-v)\|_{2}$. Moreover, the behavior near the extremal functions set $\mathcal{M}$ as shown in \cite[Proposition 2]{CFW13}, i.e., for all $u\in \dot{H}^s(\mathbb{R}^N)$ satisfying $\mathrm{dist}(u,\mathcal{M})< \|(-\Delta)^{\frac{s}{2}}u\|_{2}$, then
    \begin{align}\label{c13nb}
    \mathrm{dist}(u,\mathcal{M})^2
    & \geq \|(-\Delta)^{\frac{s}{2}}  u\|^2_{2}
    -\mathcal{S}_0\|u\|^2_{2^*}
    \nonumber \\
    & \geq \frac{4s}{N+2+2s}\mathrm{dist}(u,\mathcal{M})^2
    +o\left(\mathrm{dist}(u,\mathcal{M})^2\right),
    \end{align}
    which implies that
    \begin{align}\label{ubccfw}
    c_{\mathrm{BE}}\leq c^{\mathrm{spec}}_{\mathrm{BE}}:=\frac{4s}{N+2+2s},\quad \mbox{for all}\ N\geq 1.
    \end{align}
    We refer to the recent works \cite{CLT24,CLT23,CLT24-2,DEFFS22} regarding the explicit lower bound of $c_{\mathrm{BE}}$.
    Now, let us mention the minimizing problem
    \begin{equation*}
    c_{\mathrm{BE}} =\inf_{u\in \dot{H}^s(\mathbb{R}^N)\setminus \mathcal{M}}\Phi(u),\quad \mbox{where}\ \Phi(u)=\frac{\|(-\Delta)^{\frac{s}{2}}  u\|^2_{2}
    -\mathcal{S}_0\|u\|^2_{2^*}}
    {\mathrm{dist}(u,\mathcal{M})^2}.
    \end{equation*}
    Recently, K\"{o}nig \cite{Ko22} provided an upper bound with strict inequality $c_{\mathrm{BE}}< c^{\mathrm{spec}}_{\mathrm{BE}}$ for all $N\geq 2$, by taking the test function $U+\epsilon \varphi_2$ with $0<\epsilon\ll 1$, i.e,
    \begin{align}\label{cbeub1}
    c_{\mathrm{BE}}\leq \Phi(U+\epsilon \varphi_2)
    <c^{\mathrm{spec}}_{\mathrm{BE}},\quad \mbox{for}\ \epsilon\ll 1.
    \end{align}
    Here $\varphi_2$ is an extremal function of the following spectral gap inequality: let $T_{U}\mathcal{M}$ be the tangent space of $\mathcal{M}$ at $U$, for all $\varphi\in (T_{U}\mathcal{M})^\bot$,
    \begin{align*}
    \|(-\Delta)^{\frac{s}{2}}  \varphi\|^2_{2}
    -(2^*-1)
    \int_{\mathbb{R}^N}U^{2^*-2}\varphi^2\mathrm{d}x
    \geq c^{\mathrm{spec}}_{\mathrm{BE}}\|(-\Delta)^{\frac{s}{2}}\varphi\|^2_{2}.
    \end{align*}
    Furthermore, K\"{o}nig \cite{Ko25} also proved that
    \begin{equation}\label{cbeub2}
    c_{\mathrm{BE}}<c^{\mathrm{2-peak}}_{\mathrm{BE}}:=2-2^{\frac{2}{2^*}}
    \end{equation}
    for all $N\geq 1$, by taking the test function $u_\lambda(x)=U(x)+U_{\lambda,0}$ with $\lambda$ sufficiently small. Combining the upper estimates \eqref{cbeub1} and \eqref{cbeub2}, K\"{o}nig \cite{Ko25} demonstrated an interesting phenomenon: there exists a minimizer of $c_{\mathrm{BE}}$ for all $N\geq 2$, by using a concentration-compactness type argument on the distance functional $\mathrm{dist}(u,\mathcal{M})$. The key step in proving the existence of minimizers for $c_{\mathrm{BE}}$ appears to be showing the strict inequality $c_{\mathrm{BE}}<c^{\mathrm{spec}}_{\mathrm{BE}}$. While for $N=1$, K\"{o}nig \cite{Ko23} showed that there exists a neighborhood $\mathcal{N} \subset \dot{H}^s(\mathbb{R}^N)$ of $\mathcal{M}$ such that, for all $u\in \mathcal{N}\setminus \mathcal{M}$, $\Phi(u)\geq c^{\mathrm{spec}}_{\mathrm{BE}}$, and the author conjectured that $c_{\mathrm{BE}}=c^{\mathrm{spec}}_{\mathrm{BE}}$ and $c_{\mathrm{BE}}$ may  not have a minimizer. Very recently, Peteranderl, Wei and Wu \cite{PWW26} proved that this conjecture holds when $s$ closes to $1/2$. For more results concerning the existence of minimizers of stability constants for other kinds of inequalities, the readers may refer to \cite{CFLL24,CGK25,DTW25,TZZ24,WW24,ZZZ25}.
\subsection{Problem setup and main results}
    Combining the fractional Sobolev inequality \eqref{FSI} and the HLS inequality \eqref{hlsi}, we are going to consider the following fractional nonlocal Sobolev inequality
    \begin{equation}\label{NSI}
    \|(-\Delta)^{\frac{s}{2}} u\|^2_{2}
    \geq \mathcal{S}_{\alpha}\left(\int_{\mathbb{R}^N}(|x|^{-\alpha} \star |u|^{2_{\alpha}^{\ast}})|u|^{2_{\alpha}^{\ast}} \mathrm{d}x\right)^{\frac{1}{2_{\alpha}^{\ast}}}, \quad \forall u\in \dot{H}^s(\mathbb{R}^N),
    \end{equation}
    where $N\geq 1$, $0<s<\frac{N}{2}$, $0<\alpha<N$, $2_{\alpha}^{\ast}:=\frac{2N-\alpha}{N-2s}$, and $\star$ denotes standard convolution which means $(f\star g)(x)=\int_{\mathbb{R}^N}f(x-y)g(y)\mathrm{d}y$.
    Note that when $\alpha=0$, \eqref{NSI} reduces to the classical fractional Sobolev inequality \eqref{FSI}.

    The sharp constant $\mathcal{S}_{\alpha}$ in \eqref{NSI} can be defined as
    \begin{equation*}
    \mathcal{S}_{\alpha}= \inf_{u\in \dot{H}^s(\mathbb{R}^N)\backslash\{0\}}
    \frac{\|(-\Delta)^{\frac{s}{2}} u\|^2_{2}}{
    \left(\int_{\mathbb{R}^N}(|x|^{-\alpha} \star |u|^{2_{\alpha}^{\ast}})|u|^{2_{\alpha}^{\ast}} \mathrm{d}x\right)^{\frac{1}{2_{\alpha}^{\ast}}}}.
    \end{equation*}
    By using HLS inequality and the classical Sobolev inequality, it is not difficult to verify that
    \begin{equation}\label{defsa}
    \mathcal{S}_{\alpha}
    =\mathcal{S}_0\mathcal{C}_{\mathrm{HLS}}^{-\frac{1}{2_{\alpha}^{\ast}}},
    \end{equation}
    where $\mathcal{S}_0$ is the sharp Sobolev constant given in \eqref{FSI}, and $\mathcal{C}_{\mathrm{HLS}}$ is the sharp constant of HLS inequality given in \eqref{defhlsbc}. Moreover, $\mathcal{S}_{\alpha}$ is attained if and only if by Talenti bubbles. Here, we write
    \begin{align}\label{defU}
    U_\alpha(x)=
    \mathcal{A}U(x) \quad\mbox{with}\
    \mathcal{A}=\left(\mathcal{S}_\alpha^{\frac{2_{\alpha}^{\ast}}
    {2_{\alpha}^{\ast}-1}}
    \mathcal{S}_0^{-\frac{2^*}{2^*-2}}\right)^{1/2}
    =\mathcal{S}_0^{\frac{(N-\alpha)(2s-N)}{4s(N-\alpha+2s)}}
    \mathcal{C}_{\mathrm{HLS}}^{\frac{2s-N}{2(N-\alpha+2s)}},
    \end{align}
    which is a solution of the following related Euler-Lagrange equation
    \begin{equation}\label{ele}
    (-\Delta)^s u=(|x|^{-\alpha}\star |u|^{2_{\alpha}^{\ast}})|u|^{2_{\alpha}^{\ast}-2}u \quad \mbox{in}\ \mathbb{R}^N,\quad u\in \dot{H}^s(\mathbb{R}^N).
    \end{equation}

    Recently, Deng et al. \cite{DTYZ24} obtained the stability of inequality \eqref{NSI} for $s=1$, Ye and Zhang \cite{YeZ25} for $s=2$, and also Deng et al. \cite{DLYZ25} for $0<s<1$. Particularly, Lu, Yang and Zhao \cite{LYZ25} proved that for $0<s<\frac{N}{2}$, $0<\alpha<N$ with $\alpha\leq 4s$, there exists a constant $c_{\mathrm{NS}}>0$ such that
    \begin{align}\label{srb}
    \|(-\Delta)^{\frac{s}{2}} u\|^2_{2}
    -\mathcal{S}_{\alpha}\left(\int_{\mathbb{R}^N}(|x|^{-\alpha} \star |u|^{2_{\alpha}^{\ast}})|u|^{2_{\alpha}^{\ast}} \mathrm{d}x\right)^{\frac{1}{2_{\alpha}^{\ast}}}
    \geq c_{\mathrm{NS}} \mathrm{dist}(u,\mathcal{M})^2.
    \end{align}
    In fact, using HLS inequality, from the work of Chen et al. \cite{CFW13} we know that \eqref{srb} holds without the restriction $\alpha\leq 4s$, and the sharp stability constant satisfies $c_{\mathrm{NS}}\geq c_{\mathrm{BE}}$.

    In present paper, we will show $c_{\mathrm{NS}}$ also can be attained and $c_{\mathrm{NS}}> c_{\mathrm{BE}}$ which indicates the nonlocal term has a profound impact, that is, following the recent work of K\"{o}nig \cite{Ko25} stated as previous, we consider the following minimization problem
    \begin{align*}
    c_{\mathrm{NS}}:
    =\inf_{u\in \dot{H}^s(\mathbb{R}^N)
    \setminus \mathcal{M}}
    \mathfrak{L}(u)>0,
    \end{align*}
    where
    \begin{align}\label{defbdte}
    \mathfrak{L}(u):=\frac{\|(-\Delta)^{\frac{s}{2}} u\|^2_{2}
    -\mathcal{S}_{\alpha}\left(\int_{\mathbb{R}^N}(|x|^{-\alpha} \star |u|^{2_{\alpha}^{\ast}})|u|^{2_{\alpha}^{\ast}} \mathrm{d}x\right)^{\frac{1}{2_{\alpha}^{\ast}}}}
    {\mathrm{dist}(u,\mathcal{M})^2}.
    \end{align}
    We first establish the strict spectral bound in dimensions $N\geq2$ and the strict two-peak bound in all dimensions.
    \begin{theorem}\label{thmcnsub}
    Let $N\geq 2$, $0<s<\frac{N}{2}$, $0<\alpha<N$. Then the sharp stability constant $c_{\mathrm{NS}}$ satisfies
    \begin{align}\label{cnsubs}
    c_{\mathrm{NS}}<c^{\mathrm{spec}}_{\mathrm{NS}}
    :
    =\frac{2\{4s(N+1)(N+2s)+[N(N+2)-4Ns-4s^2]\alpha-(N+2-2s)\alpha^2\}}
    {(2N+2-\alpha)(N+2s)(N+2+2s)}.
    \end{align}
    \end{theorem}
    \begin{theorem}\label{thmcnsub2}
    Let $N\geq 1$, $0<s<\frac{N}{2}$ and $0<\alpha<N$. Then
    \begin{align}\label{cnsubt}
    c_{\mathrm{NS}}<c^{\mathrm{2\mbox{-}peak}}_{\mathrm{NS}}
    :=2-2^{\frac{1}{2_{\alpha}^{\ast}}}.
    \end{align}
    \end{theorem}
    \begin{remark}\label{remubs}\rm
The bound $c^{\mathrm{spec}}_{\mathrm{NS}}$ in Theorem \ref{thmcnsub} is referred to as the spectral bound, since its proof in Section \ref{sup} relies on a test function associated with two eigenvalue problems. Likewise, $c^{\mathrm{2\text{-}peak}}_{\mathrm{NS}}$ in Theorem \ref{thmcnsub2} is called the two-peak bound, as it is derived in Subsection \ref{tbup} by testing with $U+U_{\lambda,0}$ for $\lambda\ll 1$. A direct verification shows that
\[
c^{\mathrm{spec}}_{\mathrm{NS}}>c_{\mathrm{BE}}^{\mathrm{spec}}
\quad\text{and}\quad
c^{\mathrm{2\text{-}peak}}_{\mathrm{NS}}>c_{\mathrm{BE}}^{\mathrm{2\text{-}peak}}
\quad\text{for all } 0<\alpha<N,
\]
where $c_{\mathrm{BE}}^{\mathrm{spec}}$ and $c_{\mathrm{BE}}^{\mathrm{2\text{-}peak}}$ are the corresponding classical upper bounds defined in \eqref{cbeub1} and \eqref{cbeub2}.
\end{remark}
    \begin{remark}\label{remubsneq0}\rm
The proof of Theorem \ref{thmcnsub} covers the vanishing cubic coefficient by a fourth-order expansion. The restriction $N\geq2$ is used in the choice of the second spherical harmonic with nonzero cubic moment; in dimension one every second harmonic has zero cubic moment.
\end{remark}
    In dimensions $N\geq2$, the two strict bounds lead to the following attainment result.
    \begin{theorem}\label{thmHLSsce}
    Let $N\geq 2$, $0<s<\frac{N}{2}$, $0<\alpha<N$. Then there is $u_0\in \dot{H}^s(\mathbb{R}^N)
    \setminus \mathcal{M}$ such that
    $\mathfrak{L}(u_0)=c_{\mathrm{NS}}$.
    \end{theorem}
    \begin{remark}\label{remcns}\rm
    From HLS inequality, it is obvious that $c_{\mathrm{NS}}\geq c_{\mathrm{BE}}\geq \frac{\beta_s}{N}$ for a constant $\beta_s>0$ with explicit form depending on $s$, see \cite{CLT24,CLT23,CLT24-2} for details. Furthermore, for $N\geq2$, by Theorem \ref{thmHLSsce} and HLS inequality,
    \begin{align*}
    c_{\mathrm{NS}}
    & =\frac{\|(-\Delta)^{\frac{s}{2}} u_0\|^2_{2}
    -\mathcal{S}_{\alpha}\left(\int_{\mathbb{R}^N}(|x|^{-\alpha} \star |u_0|^{2_{\alpha}^{\ast}})|u_0|^{2_{\alpha}^{\ast}} \mathrm{d}x\right)^{\frac{1}{2_{\alpha}^{\ast}}}}
    {\mathrm{dist}(u_0,\mathcal{M})^2}
    \\
    & \geq \frac{\|(-\Delta)^{\frac{s}{2}} u_0\|^2_{2}
    -\mathcal{S}_0\left(\int_{\mathbb{R}^N}|u_0|^{2^{\ast}}
    \mathrm{d}x\right)^{\frac{2}{2^{\ast}}}}
    {\mathrm{dist}(u_0,\mathcal{M})^2}
    \geq c_{\mathrm{BE}},
    \end{align*}
The first inequality is strict by the equality characterization in HLS inequality, since $u_0\notin\mathcal M$. Hence $c_{\mathrm{NS}}>c_{\mathrm{BE}}$.
\end{remark}

\begin{remark}\label{remse1}\rm
Recently, Zhang \cite{Zh26} investigated the attainment of the sharp stability constant for the first-order nonlocal Sobolev inequality ($s=1$). However, there appear to be some difficulties in the derivation of the spectral bound and the asymptotic expansion of the two-bubble configuration. In particular, the nonlocal contribution to the second variation and the possible vanishing of the cubic coefficient require further analysis. In the present paper, we address these issues in the more general fractional setting.
\end{remark}

\subsection{Proof strategy}\label{subsect:novelty}

In higher dimensions $N\geq 2$, the existence proof uses two strict upper bounds, which exclude distinct losses of compactness. The spectral bound excludes convergence to the extremal manifold, whereas the two-peak bound excludes splitting of a minimizing sequence.

For the spectral bound, we use stereographic projection and the Funk--Hecke formula to analyze the two eigenvalue problems \eqref{Pwhlep} and \eqref{Pwhlep2}. A perturbation in the second spherical harmonic space gives the explicit threshold \eqref{cnsubs}. If the cubic coefficient is nonzero, the sign of the perturbation can be chosen to lower the quotient below this threshold. If it vanishes, we expand to fourth order and use positivity of the spherical Riesz operator to establish the same strict inequality. The two-peak estimate requires separate control of the interactions between the bubbles in the energy and in the nonlocal integral; see \eqref{TEF}.

To exclude convergence to the extremal manifold, we establish
\begin{align}\label{novelty_liminf}
\liminf_{n\to\infty}\mathfrak{L}(u_n)\geq c^{\mathrm{spec}}_{\mathrm{NS}}
\end{align}
whenever $\mathrm{dist}(u_n,\mathcal M)\to0$ and the Sobolev norms of $u_n$ are bounded away from zero. The main difficulty in this local analysis occurs when $4s<\alpha<N$, for which $1<2_\alpha^\ast<2$. A second-order expansion for arbitrary Sobolev perturbations cannot be justified by the usual quadratic remainder estimate. We address this issue through the compactness argument in Lemma \ref{propcetl}, inspired by the work of Figalli and Zhang\cite{FZ22}. This difficulty is distinct from the expansion along a fixed spherical harmonic, where the perturbation divided by the bubble is uniformly bounded.
Following the arguments established by K\"{o}nig \cite{Ko25}, we normalize a minimizing sequence and extract a nonzero weak limit modulo translations and dilations. The two-peak bound and the splitting estimates then yield strong convergence. Proposition \ref{prop:sc}, together with the strict spectral bound and \eqref{novelty_liminf}, ensures that the limit lies outside $\mathcal M$. Finally, attainment allows us to use the equality characterization in the HLS inequality to obtain the strict comparison with $c_{\mathrm{BE}}$.

\subsection{Structure of the paper}\label{subsect:structrue}

The remainder of this paper is organized as follows.
Section \ref{sectnpr} collects the necessary preliminaries, including the stereographic projection, the Funk--Hecke formula, and several auxiliary estimates.
Section \ref{sup} analyzes two linear eigenvalue problems associated with the nonlocal operator. The spectral gap inequalities established there (Proposition \ref{propevl}) are crucial for deriving the spectral upper bound for $c_{\mathrm{NS}}$ and for controlling sequences near $\mathcal{M}$. As a byproduct, we also prove a compactness lemma (Lemma \ref{propcetl}) tailored to the subquadratic regime $4s<\alpha<N$.
Section \ref{sectem} contains the core of the paper. We derive the two-peak upper bound for $c_{\mathrm{NS}}$ by testing $\mathfrak{L}$ on sums of two separated bubbles (Lemma \ref{lemma:ulc}), and then establish the existence of minimizers via a concentration-compactness argument.

\section{Notation and preliminary results}\label{sectnpr}

    In this section, we introduce some notation--primarily adapted from \cite[Section 2]{LLTX23}--that is useful for handling the convolution term in the fractional nonlocal Sobolev-type inequality. We first introduce the following function
    \begin{align*}
    \rho(x)=\left(\frac{2}{1+|x|^2}\right)^{1/2},
    \end{align*}
    and use $\mathbb{S}^N$ to denote the unit sphere in $\mathbb{R}^{N+1}$, i.e.,
    \begin{align*}
    \mathbb{S}^N
    =\left\{\xi=(\xi_1,\xi_2,\ldots,\xi_{N+1})\in\mathbb{R}^{N+1}
    \Big|\sum^{N+1}_{j=1}\xi_j^2=1\right\},
    \end{align*}
    and $g_{ij}$ ($1\leq i,j\leq N+1$) stand for the metric on $\mathbb{S}^N$, which is inherited from $\mathbb{R}^{N+1}$.
    We denote the stereographic projection $\mathcal{P}: \mathbb{R}^N\mapsto \mathbb{S}^N\setminus\{(0,0,\ldots,0,-1)\}$ by
    \begin{align}\label{defsp}
    \mathcal{P}x=\left(\frac{2x}{1+|x|^2},\frac{1-|x|^2}{1+|x|^2}\right),
    \end{align}
    and its inverse map $\mathcal{P}^{-1}: \mathbb{S}^N\setminus\{(0,0,\ldots,0,-1)\}\mapsto \mathbb{R}^N$ by
    \begin{align*}
    \mathcal{P}^{-1}\xi
    =\left(\frac{\xi_1}{1+\xi_{N+1}},\frac{\xi_2}{1+\xi_{N+1}},\ldots,
    \frac{\xi_N}{1+\xi_{N+1}}\right).
    \end{align*}
    From \cite{FL12} we have
    \begin{align}\label{PxPy}
    g_{ij}=\rho^4(x)\delta_{i,j},\ |\mathcal{P}x-\mathcal{P}y|=|x-y|\rho(x)\rho(y).
    \end{align}
    The Jacobian determinant of this transformation is well-known as
    \begin{align*}
    J_\mathcal{P}(x)=\rho^{2N}(x),
    \end{align*}
    which implies that
    \begin{align*}
    \int_{\mathbb{S}^N}\varphi(\xi)\mathrm{d}\xi
    =\int_{\mathbb{R}^N}\varphi(\mathcal{P}x)J_\mathcal{P}(x)
    \mathrm{d}x
    \end{align*}
    for any integrable function $\varphi$ on $\mathbb{S}^N$.
    For any $f: \mathbb{R}^N\mapsto \mathbb{R}$, we denote the weighted pushforward map $\mathcal{P}_*f: \mathbb{S}^N\setminus\{(0,0,\ldots,0,-1)\}\mapsto \mathbb{R}$ by
    \begin{align*}
    \mathcal{P}_*f(\xi)
    =\left[\rho(\mathcal{P}^{-1}\xi)\right]^{2s-N}f(\mathcal{P}^{-1}\xi),
    \end{align*}
    and for any
    $F: \mathbb{S}^N\setminus\{(0,0,\ldots,0,-1)\}\mapsto \mathbb{R}$, we denote the weighted pushback map $\mathcal{P}^*F: \mathbb{R}^N\mapsto \mathbb{R}$ by
    \begin{align*}
    \mathcal{P}^*F(x)
    =\left[\rho(x)\right]^{N-2s}F(\mathcal{P}x).
    \end{align*}

    We also introduce the spherical harmonic functions, which are related to the spectral properties of the Laplace-Beltrami operator on the sphere $\mathbb{S}^N$ (see \cite[p.162]{BGM71} for details). In fact, we have the following orthogonal decomposition:
    \begin{align}\label{od}
    L^2(\mathbb{S}^N)= \bigoplus^\infty_{k=0}\mathcal{H}^{N+1}_k,
    \end{align}
    where $\mathcal{H}^{N+1}_k$ denotes the mutually orthogonal subspace of the restriction on $\mathbb{S}^N$ of real, homogeneous harmonic polynomials of degree of $k$, and
    \begin{align*}
    \dim\mathcal H^{N+1}_k=\binom{N+k}{k}-\binom{N+k-2}{k-2},
    \end{align*}
    with the second binomial coefficient interpreted as zero for $k<2$. For each $\alpha\in (0,N)$ and integer $k\geq 0$, let us denote
    \begin{align}\label{defev}
    \mu_k(\alpha)=2^{N-\alpha}\pi^{\frac{N}{2}}
    \frac{\Gamma(k+\frac{\alpha}{2})\Gamma(\frac{N-\alpha}{2})}
    {\Gamma(\frac{\alpha}{2})\Gamma(k+N-\frac{\alpha}{2})},
    \end{align}
    where $\Gamma$ denotes the Gamma function $\Gamma(\gamma):=\int^{\infty}_0 t^{\gamma-1} e^{-t}\mathrm{d}t$ for $\gamma>0$. In particular,
    \begin{align}\label{defevs}
    \mu_0(\alpha)=2^{N-\alpha}\pi^{\frac{N}{2}}\cdot
    \frac{\Gamma(\frac{N-\alpha}{2})}
    {\Gamma(\frac{2N-\alpha}{2})},
    \ \mu_1(\alpha)=\frac{\alpha\mu_0(\alpha)}{2N-\alpha},
    \ \mu_2(\alpha)=\frac{\alpha(\alpha+2)
    \mu_0(\alpha)}
    {(2N+2-\alpha)(2N-\alpha)}.
    \end{align}
    By using the following Funk-Hecke formula (see \cite[Section 2.5]{AH12})
    \begin{align}\label{FHf}
    \int_{\mathbb{S}^N}
    \frac{1}{|\xi-\eta|^{\alpha}}
    Y(\eta)
    \mathrm{d}\eta
    & =\mu_k(\alpha)Y(\xi),\quad \mbox{for all}\ Y\in \mathcal{H}^{N+1}_k,
    \end{align}
    Li et al. in \cite[Lemma 2.3]{LLTX23} deduced that for all $Y\in \mathcal{H}^{N+1}_k$,
    \begin{align}\label{FHc1}
    \int_{\mathbb{S}^N}\int_{\mathbb{S}^N}
    \frac{1}{|\xi-\eta|^{N-2s}}\frac{1}{|\eta-\sigma|^{\alpha}}
    Y(\sigma)
    \mathrm{d}\sigma\mathrm{d}\eta
    & =\mu_k(N-2s)\mu_k(\alpha)Y(\xi),
    \\ \label{FHc2}
    \int_{\mathbb{S}^N}\int_{\mathbb{S}^N}
    \frac{1}{|\xi-\eta|^{N-2s}}\frac{1}{|\eta-\sigma|^{\alpha}}
    Y(\eta)
    \mathrm{d}\sigma\mathrm{d}\eta
    & =\mu_k(N-2s)\mu_0(\alpha)Y(\xi).
    \end{align}
\section{Spectral upper bound}\label{sup}
    In this section, we first introduce two eigenvalue problems, and then, based on the classification of their eigenvalues, continue analyzing the behavior of sequences near the extremal manifold $\mathcal{M}$. Finally, we prove the spectral upper bound for $c_{\mathrm{NS}}$ by constructing an appropriate test function. It is worth mentioning that the behavior of sequences near $\mathcal{M}$ and the strict spectral upper bound exclude the minimizing sequence for $c_{\mathrm{NS}}$ tends to $\mathcal{M}$.
\subsection{Two eigenvalue problems}\label{subsectevp}
    Let us first consider the following eigenvalue problem
    \begin{equation}\label{Pwhlep}
    (-\Delta)^s \varphi
    =\nu\left(|x|^{-\alpha} \star U_\alpha^{2_{\alpha}^{\ast}}\right)
    U_\alpha^{2_{\alpha}^{\ast}-2}\varphi\quad \mbox{in}\ \mathbb{R}^N,\quad \varphi\in \dot{H}^s(\mathbb{R}^N)\setminus\{0\},
    \end{equation}
    which is equivalent to
    \begin{equation}\label{Pwhlep1}
    (-\Delta)^s \varphi
    =\nu U^{2^{\ast}-2}\varphi\quad \mbox{in}\ \mathbb{R}^N,\quad \varphi\in \dot{H}^s(\mathbb{R}^N)\setminus\{0\}.
    \end{equation}
    From \cite{CFW13}, it is not difficult to verify that
    \begin{align}\label{defnu}
    \nu_0=1<\nu_1=\frac{N+2s}{N-2s}<\nu_2=\frac{(N+2s)(N+2+2s)}{(N+2-2s)(N-2s)}<\cdots
    \end{align}
    with the corresponding eigenfunctions
    \begin{align*}
    \varphi_k\in \mathrm{Span}\left\{
    [J_\mathcal{P}(x)]^{\frac{1}{2^*}}\omega_{k,j}(\mathcal{P}x),
    j=1,\ldots,\dim\mathcal H^{N+1}_k\right\},\quad k=0,1,2,\ldots
    \end{align*}
    where $\omega_{k,j}$ is the spherical harmonic of degree $k$ (i.e., the restriction to $\mathbb{S}^N$ of the homogeneous harmonic polynomial on $\mathbb{R}^{N+1}$ of degree $k$).

    Next, let us consider another eigenvalue problem
    \begin{equation}\label{Pwhlep2}
    (-\Delta)^s \psi
    =\tau\left(|x|^{-\alpha} \star \left(U_\alpha^{2_{\alpha}^{\ast}-1}\psi\right)\right)
    U_\alpha^{2_{\alpha}^{\ast}-1}\quad \mbox{in}\ \mathbb{R}^N,\quad \psi\in \dot{H}^s(\mathbb{R}^N)\setminus\{0\}.
    \end{equation}
    Since
    \begin{align*}
    \int_{\mathbb{S}^N}|\mathcal{P}_*\psi(\xi)|^2\mathrm{d}\xi
    =\int_{\mathbb{R}^N}|\psi(x)|^2|\rho(x)|^{4s}\mathrm{d}x
    & \leq \left(\int_{\mathbb{R}^N}|\psi(x)|^{2^*}\mathrm{d}x
    \right)^{\frac{2}{2^*}}
    \left(\int_{\mathbb{R}^N}|\rho(x)|^{\frac{4s\cdot2^*}{2^*-2}}
    \mathrm{d}x\right)^{\frac{2^*-2}{2^*}}
    \\
    & \leq C\|(-\Delta)^{\frac{s}{2}} \psi\|^2_{2}
    \left(\int_{\mathbb{R}^N}(1+|x|^2)^{-N}
    \mathrm{d}x\right)^{\frac{2s}{N}}
    \\
    & \leq C\|(-\Delta)^{\frac{s}{2}} \psi\|^2_{2}<\infty,
    \end{align*}
    it follows, as in the proof of \cite[Lemma 3.5]{LLTX23} with minor changes, that \eqref{Pwhlep2} is equivalent to
    \begin{equation}\label{Pwhlep2b}
    \Psi(\xi)=\tau G(N,s)A(N,s,\alpha)
    2^{-(2_{\alpha}^{\ast}-1)(N-2s)}
    \int_{\mathbb{S}^N}\int_{\mathbb{S}^N}
    \frac{1}{|\xi-\eta|^{N-2s}}\frac{1}{|\eta-\sigma|^{\alpha}}
    \Psi(\sigma)
    \mathrm{d}\sigma\mathrm{d}\eta,
    \end{equation}
    where $\Psi(\xi)=\mathcal{P}_*\psi(\xi)$, and
    \begin{align*}
    G(N,s)=\frac{\Gamma(\frac{N-2s}{2})}{2^{2s}\pi^{\frac{N}{2}}\Gamma(s)},\  A(N,s,\alpha)=
    \frac{2^{2s}\Gamma(\frac{N+2s}{2})\Gamma(\frac{2N-\alpha}{2})}
    {\pi^{\frac{N}{2}}\Gamma(\frac{N-2s}{2})\Gamma(\frac{N-\alpha}{2})}.
    \end{align*}
    Since $\Psi=\mathcal{P}_*\psi\in L^2(\mathbb{S}^N)\setminus\{0\}$, we decompose it as the following:
    \begin{align*}
    \Psi(\xi)=\sum^\infty_{k=0}\sum^{\mathrm{dim} \mathcal{H}^{N+1}_k}_{j=1}\Psi_{k,j}Y_{k,j}(\xi),
    \end{align*}
    where $\Psi_{k,j}=\int_{\mathbb{S}^N}\Psi(\xi)Y_{k,j}(\xi)\mathrm{d}\xi$.
    Then combining \eqref{FHc1} with \eqref{Pwhlep2b}, we have that for any $k\geq 0$ and $1\leq j\leq \mathrm{dim} \mathcal{H}^{N+1}_k$,
    \begin{align}\label{Pwhlep2bf}
    \Psi_{k,j}=\tau G(N,s)A(N,s,\alpha)
    2^{-(2_{\alpha}^{\ast}-1)(N-2s)}
    \mu_k(N-2s)\mu_k(\alpha)\Psi_{k,j}.
    \end{align}
    Since $\Psi\not\equiv0$, at least one coefficient $\Psi_{k,j}$ is nonzero. For every such coefficient, \eqref{Pwhlep2bf} implies
    \begin{align}\label{Pwhlep2bfc}
    \tau G(N,s)A(N,s,\alpha)
    2^{-(2_{\alpha}^{\ast}-1)(N-2s)}
    \mu_k(N-2s)\mu_k(\alpha)=1,
    \end{align}
    Conversely, for each $k\geq0$, the value of $\tau$ determined by \eqref{Pwhlep2bfc} yields an eigenvalue, with eigenfunctions obtained from spherical harmonics of degree $k$. The resulting eigenvalues are
    \begin{align}\label{deftau}
    \tau_0=1
    &<\tau_1=\frac{(N+2s)(2N-\alpha)}{\alpha(N-2s)}
    \nonumber\\
    &<\tau_2=\frac{(N+2s)(N+2+2s)(2N-\alpha)(2N+2-\alpha)}
    {(N+2-2s)(N-2s)\alpha(\alpha+2)}<\cdots
    \end{align}
    with the corresponding eigenfunctions for \eqref{Pwhlep2} that
    \begin{align*}
    \mathcal{P}_*\psi_k(\xi)\in \mathrm{Span}\left\{\omega_{k,j}(\xi),
    j=1,\ldots,\dim\mathcal H^{N+1}_k\right\},\quad k=0,1,2,\ldots,
    \end{align*}
    that is,
    \begin{align*}
    \psi_k\in \mathrm{Span}\left\{
    [J_\mathcal{P}(x)]^{\frac{1}{2^*}}\omega_{k,j}(\mathcal{P}x),
    j=1,\ldots,\dim\mathcal H^{N+1}_k\right\},\quad k=0,1,2,\ldots,
    \end{align*}
    thanks to
    \begin{align*}
    \Psi (\xi)
    =\mathcal{P}_*\psi(\xi)
    =[\rho(\mathcal{P}^{-1}\xi)]^{2s-N}\psi(\mathcal{P}^{-1}\xi),\quad [\rho(x)]^{N-2s}
    =\left(\frac{2}{1+|x|^2}\right)^{\frac{N-2s}{2}}
    =[J_\mathcal{P}(x)]^{\frac{1}{2^*}}.
    \end{align*}
    Note that the set of extremal functions is $\mathcal{M}=\{cU_{\lambda,z}: c\in\mathbb{R}, \lambda>0,z\in\mathbb{R}^N\}$, then
    \begin{align*}
    T_{U}\mathcal{M}
    & =\mathrm{Span}\left\{U,\ \frac{\partial U_{\lambda,0}}{\partial \lambda}\Big|_{\lambda=1},\
    \frac{\partial U}{\partial x_i}, i=1,\ldots,N\right\}
    \\
    &= \mathrm{Span}\left\{
    [J_\mathcal{P}(x)]^{\frac{1}{2^*}}\omega_{k,j}(\mathcal{P}x),\  k=0,1,\ \mbox{and}\
    j=1,\ldots,\dim\mathcal H^{N+1}_k\right\}.
    \end{align*}
    Therefore, from the above analysis, we directly obtain the following spectral gap inequalities.
    \begin{proposition}\label{propevl}
    Let $\varphi\in (T_{U}\mathcal{M})^\bot$. Then
    \begin{align}\label{sgi1}
    \|(-\Delta)^{\frac{s}{2}} \varphi\|^2_{2}
    \geq \nu_2\int_{\mathbb{R}^N}\left(|x|^{-\alpha} \star U_\alpha^{2_{\alpha}^{\ast}}\right)
    U_\alpha^{2_{\alpha}^{\ast}-2}\varphi^2\mathrm{d}x,
    \end{align}
    and
    \begin{align}\label{sgi2}
    \|(-\Delta)^{\frac{s}{2}} \varphi\|^2_{2}
    \geq \tau_2\int_{\mathbb{R}^N}
    \left(|x|^{-\alpha} \star \left(U_\alpha^{2_{\alpha}^{\ast}-1}\varphi\right)\right)
    U_\alpha^{2_{\alpha}^{\ast}-1}\varphi\mathrm{d}x,
    \end{align}
    where $\nu_2$ and $\tau_2$ are given in \eqref{defnu} and \eqref{deftau} respectively. Moreover, equality in either \eqref{sgi1} or \eqref{sgi2} holds if and only if
    \begin{align}\label{efsi}
    \varphi(x)=[J_\mathcal{P}(x)]^{\frac{1}{2^*}}\omega_2(\mathcal{P}x)
    \end{align}
    up to constants, where $\omega_2$ is a spherical harmonic of degree $2$ on $\mathbb{S}^N$, i.e., the restriction to $\mathbb{S}^N$ of a homogeneous harmonic polynomial on $\mathbb{R}^{N+1}$ of degree $2$.
    \end{proposition}
\subsection{A compact embedding theorem}\label{cet}
    Let us recall the following algebraic inequalities, which are used in the Taylor expansions.

    \begin{lemma}\label{lemui1p*l}
    Let $a, b\in\mathbb{R}$, and $r>1$. Then for any $\kappa>0$, there exists a constant $\mathcal{C}=\mathcal{C}(r,\kappa)>0$ such that the following inequalities hold.

    $\bullet$ {\rm({\!\rm{\!\cite[Lemma 3.2]{FN19}}})} For $r\geq 2$,
    \begin{equation}\label{uinx2pb}
    |a+b|^{r}
    \leq |a|^{r}+ r|a|^{r-2}a b
    + \left[\frac{r(r-1)}{2}+\kappa\right]
    |a|^{{r}-2}|b|^2 +\mathcal{C}|b|^{r}.
    \end{equation}
    $\bullet$ \rm{({\!\rm{\!\cite[Lemma 2.4]{FZ22}}})} For $1<r<2$,
    \begin{equation}\label{uinx2pl}
    |a+b|^{r}
    \leq |a|^{r}+ r|a|^{r-2}a b
    + \left[\frac{r(r-1)}{2}+\kappa\right]
    \frac{(|a|+\mathcal{C}|b|)^{r}}
    {|a|^2+|b|^2}|b|^{2}.
    \end{equation}
    \end{lemma}
    Note that, the inequality \eqref{uinx2pb} is sufficient to handle the case $2_{\alpha}^{\ast}\geq 2$ (i.e., $0<\alpha\leq 4s$) in the stability proof. However, when $4s<\alpha<N$, which implies $1<2_{\alpha}^{\ast}<2$, a more refined compactness result is required. We now present such a result, which is crucial for the study about behavior of the sequences near $\mathcal{M}$ (see Lemma \ref{lemma:rtnm2b}).
    \begin{lemma}\label{propcetl}
    Assume $4s<\alpha<N$. Let $\{v_n\}\subset\dot{H}^s(\mathbb{R}^N)$ satisfy $\|(-\Delta)^{\frac{s}{2}} v_n\|_2=1$, and let $\epsilon_n\in (0,1)$ be a sequence of positive numbers converging to $0$. Then, for any constant $\mathcal{C}\geq 0$, it holds that
    \begin{align}\label{propcetlb}
    \left|\int_{\mathbb{R}^N}U^{2^*-2_{\alpha}^{\ast}}
    \frac{(U+\mathcal{C}|\epsilon_nv_n|)^{2_{\alpha}^{\ast}}}
    {U^2+|\epsilon_nv_n|^2}v_n^2\mathrm{d}x
    -\int_{\mathbb{R}^N}U^{2^*-2}v_n^2\mathrm{d}x\right|
    \to 0.
    \end{align}
    \end{lemma}
    \begin{proof}
    Since $\|(-\Delta)^{\frac{s}{2}} v_n\|_2=1$, passing to a subsequence if necessary, we may assume that $v_n$ converges weakly in $\dot{H}^s(\mathbb{R}^N)$ and almost everywhere to some $v\in \dot{H}^s(\mathbb{R}^N)$. It is well known that $\dot{H}^s(\mathbb{R}^N)$ embeds compactly into $L^2(\mathbb{R}^N; U^{2^*-2}\mathrm{d}x)$, whence
    \begin{align*}
    \int_{\mathbb{R}^N}U^{2^*-2}v_n^2\mathrm{d}x
    \to \int_{\mathbb{R}^N}U^{2^*-2}v^2\mathrm{d}x.
    \end{align*}
    Thus, proving \eqref{propcetl} is equivalent to establishing
    \begin{align}\label{propcetlc}
    \int_{\mathbb{R}^N}U^{2^*-2_{\alpha}^{\ast}}
    \frac{(U+\mathcal{C}|\epsilon_nv_n|)^{2_{\alpha}^{\ast}}}
    {U^2+|\epsilon_nv_n|^2}v_n^2\mathrm{d}x
    \to \int_{\mathbb{R}^N}U^{2^*-2}v^2\mathrm{d}x.
    \end{align}

    We follow the arguments in the proof of \cite[Lemma 3.4]{FZ22}, though the present setting is considerably simpler. Replacing $v_n$ by $|v_n|$ if necessary, we may assume $v_n\geq 0$. We first prove \eqref{propcetlc} under the additional assumption that $\epsilon_n v_n\leq \zeta U$ for some small constant $\zeta=\zeta(N,s,\alpha,\mathcal{C})\in (0,1)$ to be chosen later. The general case will then be obtained by removing this assumption.

    $\bullet$ {\em  Step 1: Proof of \eqref{propcetlc} under $\epsilon_n v_n\leq \zeta U$}. Since $\epsilon_n v_n$ is bounded by $\zeta U\leq U$, we have $1+\frac{\epsilon_n v_n}{U}\leq 2$, and hence
    \begin{align*}
    \int_{\mathbb{R}^N}U^{2^*-2_{\alpha}^{\ast}}
    \frac{(U+\mathcal{C}|\epsilon_nv_n|)^{2_{\alpha}^{\ast}}}
    {U^2+|\epsilon_nv_n|^2}v_n^2\mathrm{d}x
    \leq C \int_{\mathbb{R}^N}U^{2^*-2}v_n^2\mathrm{d}x.
    \end{align*}
    By the dominated convergence theorem, we deduce that
    \begin{align*}
    \int_{\mathbb{R}^N}U^{2^*-2_{\alpha}^{\ast}}
    \frac{(U+\mathcal{C}|\epsilon_nv_n|)^{2_{\alpha}^{\ast}}}
    {U^2+|\epsilon_nv_n|^2}v_n^2\mathrm{d}x
    \to \int_{\mathbb{R}^N}U^{2^*-2}v^2\mathrm{d}x\quad \mbox{as}\ n\to \infty.
    \end{align*}

    $\bullet$ {\em  Step 2: Proof of \eqref{propcetlc} in the general case}. In this part, we fix $\zeta=\zeta(N,s,\alpha,\mathcal{C})>0$ sufficiently small so that Step 1 applies.
    Observe that, by \eqref{ele2*}, $\zeta U$ is a supersolution for the operator $L(\phi):=(-\Delta)^s \phi$, i.e., $L(\zeta U)\geq 0$. Multiplying $L(\zeta U)\geq 0$ by $(\epsilon_n v_n-\zeta U)_+$ and integrating by parts yields
    \begin{align*}
    \int_{\mathbb{R}^N}\zeta (-\Delta)^{\frac{s}{2}} U(-\Delta)^{\frac{s}{2}}(\epsilon_n v_n-\zeta U)_+\mathrm{d}x\geq 0.
    \end{align*}
    Consequently, by H\"{o}lder's inequality we have
    \begin{align}\label{spsccy}
    C\epsilon_n^{-2}\int_{\{\epsilon_n v_n>\zeta U\}}|(-\Delta)^{\frac{s}{2}} U|^2\mathrm{d}x
    & \leq \epsilon_n^{-2}\zeta^2\int_{\{\epsilon_n v_n>\zeta U\}}|(-\Delta)^{\frac{s}{2}} U|^2\mathrm{d}x
    \nonumber\\
    &\quad + \epsilon_n^{-2} \int_{\{\epsilon_n v_n>\zeta U\}}\zeta (-\Delta)^{\frac{s}{2}}U
    (-\Delta)^{\frac{s}{2}}(\epsilon_n v_n-\zeta U)_+\mathrm{d}x
    \nonumber\\
    & = \epsilon_n^{-1}\zeta\int_{\{\epsilon_n v_n>\zeta U\}}(-\Delta)^{\frac{s}{2}} U(-\Delta)^{\frac{s}{2}} v_n\mathrm{d}x
    \nonumber\\
    \nonumber\\
    & \leq C' \int_{\{\epsilon_n v_n>\zeta U\}}|(-\Delta)^{\frac{s}{2}} v_n|^2\mathrm{d}x.
    \end{align}
    We now decompose $v_n=v_{n,1}+v_{n,2}$, where
    \begin{align}\label{defvn12}
    v_{n,1}:=\min\left\{v_n, \frac{\zeta U}{\epsilon_n}\right\}
    ,\quad v_{n,2}:=v_n-v_{n,1}.
    \end{align}
    As a consequence of \eqref{spsccy}, we have
    \begin{align*}
    \int_{\mathbb{R}^N}|(-\Delta)^{\frac{s}{2}}  v_{n,1}|^2\mathrm{d}x
    & = \int_{\{\epsilon_n v_n>\zeta U\}}|(-\Delta)^{\frac{s}{2}}  v_{n,1}|^2\mathrm{d}x
    + \int_{\{\epsilon_n v_n\leq \zeta U\}}|(-\Delta)^{\frac{s}{2}}  v_{n,1}|^2\mathrm{d}x
    \\
    & = \epsilon_n^{-2}\zeta^2\int_{\{\epsilon_n v_n>\zeta U\}}|(-\Delta)^{\frac{s}{2}}  U|^2\mathrm{d}x
    + \int_{\{\epsilon_n v_n\leq \zeta U\}}|(-\Delta)^{\frac{s}{2}}  v_{n}|^2\mathrm{d}x
    \\
    & \leq C \int_{\mathbb{R}^N}|(-\Delta)^{\frac{s}{2}}  v_{n}|^2\mathrm{d}x\leq C.
    \end{align*}
    It follows that $\int_{\mathbb{R}^N}|(-\Delta)^{\frac{s}{2}}  v_{n,2}|^2\mathrm{d}x \leq C$ as well. In particular, $v_{n,2}\rightharpoonup 0$ in $\dot{H}^s(\mathbb{R}^N)$ (since $|\{\epsilon_n v_n>\zeta U\}\cap B_R|\to 0$ for every $R>1$), and, up to a subsequence, both $v_n$ and $v_{n,1}$ converge weakly in $\dot{H}^s(\mathbb{R}^N)$ and almost everywhere to the same function $v\in \dot{H}^s(\mathbb{R}^N)$.

    Let $\eta\in (0,2^*-2)$ be a small exponent to be chosen. We distinguish two cases.
    {\em Case 1}. Suppose that
    \begin{align*}
    \int_{\{\epsilon_n v_n>\zeta U\}}|v_{n,1}|^{2^*}\mathrm{d}x
    > \epsilon^{-\eta}_n\int_{\{\epsilon_n v_n>\zeta U\}}\left(v_n-\frac{\zeta U}{\epsilon_n}\right)_+^{2^*}\mathrm{d}x
    = \epsilon^{-\eta}_n\int_{\{\epsilon_n v_n>\zeta U\}}|v_{n,2}|^{2^*}\mathrm{d}x.
    \end{align*}
    Since $v$ is also the weak limit of $v_{n,1}$, we may apply Step 1 to $v_{n,1}$ to obtain
    \begin{align*}
    \int_{\mathbb{R}^N}U^{2^*-2_{\alpha}^{\ast}}
    \frac{(U+\mathcal{C}|\epsilon_nv_n|)^{2_{\alpha}^{\ast}}}
    {U^2+|\epsilon_nv_n|^2}v_n^2\mathrm{d}x
    & = \left(1+O(\epsilon_n^\eta)\right)\int_{\mathbb{R}^N}U^{2^*-2_{\alpha}^{\ast}}
    \frac{(U+\mathcal{C}|\epsilon_nv_{n,1}|)^{2_{\alpha}^{\ast}}}
    {U^2+|\epsilon_nv_{n,1}|^2}v_{n,1}^2\mathrm{d}x
    \\
    & \to \int_{\mathbb{R}^N}U^{2^*-2} v^2\mathrm{d}x.
    \end{align*}

    {\em Case 2}. Assume now that
    \begin{align}\label{conditionl}
    \int_{\{\epsilon_n v_n>\zeta U\}}|v_{n,1}|^{2^*}\mathrm{d}x
    \leq \epsilon^{-\eta}_n\int_{\{\epsilon_n v_n>\zeta U\}}|v_{n,2}|^{2^*}\mathrm{d}x.
    \end{align}
    By the fractional Sobolev inequality, we have
    \begin{align}\label{claimvn2s}
    \epsilon^{2^*-2}_n
    \int_{\mathbb{R}^N}|v_{n,2}|^{2^*}\mathrm{d}x
    \leq C \epsilon^{2^*-2}_n
    \left(\int_{\mathbb{R}^N}|(-\Delta)^{\frac{s}{2}} v_{n,2}|^2
    \mathrm{d}x\right)^{\frac{2^*}{2}}
    =o(\epsilon_n^\eta),
    \end{align}
    since $\int_{\mathbb{R}^N}| (-\Delta)^{\frac{s}{2}}v_{n,2}|^2
    \mathrm{d}x\leq C$ and $2^*>2$. Combining \eqref{conditionl} and \eqref{claimvn2s}, we finally obtain
    \begin{align*}
    & \left|\int_{\mathbb{R}^N}U^{2^*-2_{\alpha}^{\ast}}
    \frac{(U+\mathcal{C}|\epsilon_nv_n|)^{2_{\alpha}^{\ast}}}
    {U^2+|\epsilon_nv_n|^2}v_n^2\mathrm{d}x
    - \int_{\mathbb{R}^N}U^{2^*-2_{\alpha}^{\ast}}
    \frac{(U+\mathcal{C}|\epsilon_nv_{n,1}|)^{2_{\alpha}^{\ast}}}
    {U^2+|\epsilon_nv_{n,1}|^2}v_{n,1}^2\mathrm{d}x\right|
    \\
    & =
    \left|\int_{\{\epsilon_n v_n>\zeta U\}}U^{2^*-2_{\alpha}^{\ast}}
    \frac{(U+\mathcal{C}|\epsilon_nv_n|)^{2_{\alpha}^{\ast}}}
    {U^2+|\epsilon_nv_n|^2}v_n^2\mathrm{d}x
    - \int_{\{\epsilon_n v_n>\zeta U\}}U^{2^*-2_{\alpha}^{\ast}}
    \frac{(U+\mathcal{C}|\epsilon_nv_{n,1}|)^{2_{\alpha}^{\ast}}}
    {U^2+|\epsilon_nv_{n,1}|^2}v_{n,1}^2\mathrm{d}x\right|
    \\
    & \leq C\left(
    \epsilon^{2^*-2}_n
    \int_{\{\epsilon_n v_n>\zeta U\}}|v_{n}|^{2^*}\mathrm{d}x
    + \epsilon^{2^*-2}_n \int_{\{\epsilon_n v_n>\zeta U\}}|v_{n,1}|^{2^*}\mathrm{d}x
    \right)
    \\
    & \leq C\left(
    \epsilon^{2^*-2}_n
    \int_{\{\epsilon_n v_n>\zeta U\}}|v_{n,2}|^{2^*}\mathrm{d}x
    + \epsilon^{2^*-2}_n \int_{\{\epsilon_n v_n>\zeta U\}}|v_{n,1}|^{2^*}\mathrm{d}x
    \right)
    \\
    & \leq C\left(1+\epsilon_n^{-\eta}\right)
    \epsilon^{2^*-2}_n
    \int_{\{\epsilon_n v_n>\zeta U\}}|v_{n,2}|^{2^*}\mathrm{d}x
    =\left(1+\epsilon_n^{-\eta}\right)o(\epsilon_n^{\eta})=o_n(1).
    \end{align*}
    Since $v$ is also the limit of $v_{n,1}$, applying Step 1 to $v_{n,1}$ completes the proof.
    \end{proof}
\subsection{Behavior of the sequences near \texorpdfstring{$\mathcal{M}$}{M}}\label{bnm}
    We establish a lower bound for the stability quotient along sequences approaching the extremal manifold.
    \begin{lemma}\label{lemma:rtnm2b}
    Let $N\geq 1$, $0<s<\frac{N}{2}$, and $0<\alpha<N$. Then for any sequence $\{u_n\}\subset \dot{H}^s(\mathbb{R}^N)\backslash \mathcal{M}$ satisfying $\inf_{n\in\mathbb{N}}\|(-\Delta)^{\frac{s}{2}} u_n\|_{2}>0$ and $\mathrm{dist}(u_n,\mathcal{M})\to 0$,
    {\small \begin{align}\label{rtnmb}
    \liminf_{n\to\infty}
    \frac{\|(-\Delta)^{\frac{s}{2}} u_n\|^2_{2}
    -\mathcal{S}_{\alpha}\left(\int_{\mathbb{R}^N}(|x|^{-\alpha} \star |u_n|^{2_{\alpha}^{\ast}})|u_n|^{2_{\alpha}^{\ast}} \mathrm{d}x\right)^{\frac{1}{2_{\alpha}^{\ast}}}}
    {\mathrm{dist}(u_n,\mathcal{M})^2}
    \geq 1-\left(\frac{2_{\alpha}^{\ast}-1}{\nu_2}
    +\frac{2_{\alpha}^{\ast}}{\tau_2}\right),
    \end{align}
    }
    where $\nu_2$ and $\tau_2$ are given in \eqref{defnu} and \eqref{deftau} respectively.
    \end{lemma}
    \begin{proof}
    By using the HLS inequality \eqref{hlsi}, we know
    \[
    \mathcal{S}_{\alpha}\left(\int_{\mathbb{R}^N}(|x|^{-\alpha} \star |u|^{2_{\alpha}^{\ast}})|u|^{2_{\alpha}^{\ast}} \mathrm{d}x\right)^{\frac{1}{2_{\alpha}^{\ast}}}
    \leq \mathcal{S}_0\|u\|^2_{2^*},\quad \forall u\in\dot{H}^s(\mathbb{R}^N),
    \]
    and the equality holds if and only if $u\in\mathcal{M}$, then from \cite[Proposition 2]{CFW13} we know that
    \begin{equation}\label{rtnmball}
    \liminf_{n\to\infty}
    \frac{\|(-\Delta)^{\frac{s}{2}} u_n\|^2_{2}
    -\mathcal{S}_{\alpha}\left(\int_{\mathbb{R}^N}(|x|^{-\alpha} \star |u_n|^{2_{\alpha}^{\ast}})|u_n|^{2_{\alpha}^{\ast}} \mathrm{d}x\right)^{\frac{1}{2_{\alpha}^{\ast}}}}
    {\mathrm{dist}(u_n,\mathcal{M})^2}
    \geq \frac{4s}{N+2+2s},
    \end{equation}
    for all $0<\alpha<N$.
    It is not difficult to verify that
    {\footnotesize\begin{align*}
    1-\left(\frac{2_{\alpha}^{\ast}-1}{\nu_2}
    +\frac{2_{\alpha}^{\ast}}{\tau_2}\right)=
    \frac{2\{4s(N+1)(N+2s)
    +[N(N+2)-4Ns-4s^2]\alpha-(N+2-2s)\alpha^2\}}
    {(2N+2-\alpha)(N+2s)(N+2+2s)}=c^{\mathrm{spec}}_{\mathrm{NS}},
    \end{align*}}\noindent
    and $c^{\mathrm{spec}}_{\mathrm{NS}}>\frac{4s}{N+2+2s}$ for all $0<\alpha<N$, thus we need to use the direct method as in \cite{BE91} to prove \eqref{rtnmb}.

    Let
    \[
    d_n:=\mathrm{dist}(u_n,\mathcal{M})=\inf_{c\in\mathbb{R}, \lambda>0, z\in\mathbb{R}^N}
    \|(-\Delta)^{\frac{s}{2}} (u_n-cU_{\lambda,z})\|_{2}.
    \]
    It is known that for each $u_n\in \dot{H}^s(\mathbb{R}^N)$, there exists $(c_n,\lambda_n,z_n)\in \mathbb{R}\times\mathbb{R}^+\times\mathbb{R}^N$ such that
    \[d_n=\|(-\Delta)^{\frac{s}{2}} (u_n-cU_{\lambda,z})\|_{2}.\]
    Let
    \[u_n=c_n U_{\lambda_n,z_n}+d_n w_n,\]
     then $w_n$ is perpendicular to $T_{c_n U_{\lambda_n,z_n}}\mathcal{M}$, $\|(-\Delta)^{\frac{s}{2}} w_n\|_{2}=1$ and
    \begin{equation*}
    \|(-\Delta)^{\frac{s}{2}} u_n\|_{2}^2=d_n^2+c_n^2\|(-\Delta)^{\frac{s}{2}} U_{\lambda_n,z_n}\|_{2}^2
    =d_n^2+c_n^2\|(-\Delta)^{\frac{s}{2}} U\|_{2}^2.
    \end{equation*}
    Therefore, from Proposition \ref{propevl} and a simple scaling argument, we have
    \begin{align*}
    \int_{\mathbb{R}^N}\left(|x|^{-\alpha} \star U_{\alpha,\lambda_n,z_n}^{2_{\alpha}^{\ast}}\right)
    U_{\alpha,\lambda_n,z_n}^{2_{\alpha}^{\ast}-2}w_n^2\mathrm{d}x
    \leq \frac{1}{\nu_2},
    \end{align*}
    and
    \begin{align*}
    \int_{\mathbb{R}^N}
    \left(|x|^{-\alpha} \star \left(U_{\alpha,\lambda_n,z_n}^{2_{\alpha}^{\ast}-1}w_n\right)\right)
    U_{\alpha,\lambda_n,z_n}^{2_{\alpha}^{\ast}-1}w_n\mathrm{d}x
    \leq \frac{1}{\tau_2},
    \end{align*}
    where $U_{\alpha,\lambda_n,z_n}=\mathcal{A}U_{\lambda_n,z_n}$ and  $\mathcal{A}$ is given in \eqref{defU},
    which are equivalent to
    \begin{align}\label{sgi1c}
    \int_{\mathbb{R}^N}\left(|x|^{-\alpha} \star U_{\lambda_n,z_n}^{2_{\alpha}^{\ast}}\right)
    U_{\lambda_n,z_n}^{2_{\alpha}^{\ast}-2}w_n^2\mathrm{d}x
    \leq \frac{1}{\mathcal{A}^{2(2_{\alpha}^{\ast}-1)}\nu_2},
    \end{align}
    and
    \begin{align}\label{sgi2c}
    \int_{\mathbb{R}^N}
    \left(|x|^{-\alpha} \star \left(U_{\lambda_n,z_n}^{2_{\alpha}^{\ast}-1}w_n\right)\right)
    U_{\alpha,\lambda_n,z_n}^{2_{\alpha}^{\ast}-1}w_n\mathrm{d}x
    \leq \frac{1}{\mathcal{A}^{2(2_{\alpha}^{\ast}-1)}\tau_2}.
    \end{align}

    If $2_{\alpha}^{\ast}\geq 2$, then from \eqref{uinx2pb} we have, for any $\kappa>0$, there exists $\mathcal{C}>0$ such that
    \begin{align*}
    |u_n|^{2_{\alpha}^{\ast}}
    &
    \leq  |c_n|^{2_{\alpha}^{\ast}}U_{\lambda_n,z_n}^{^{2_{\alpha}^{\ast}}}
    +2_{\alpha}^{\ast}|c_n|^{2_{\alpha}^{\ast}-1} U_{\lambda_n,z_n}^{2_{\alpha}^{\ast}-1}w_nd_n
    \\
    & \quad +\left[\frac{2_{\alpha}^{\ast}(2_{\alpha}^{\ast}-1)}{2}+\kappa\right]
    |c_n|^{2_{\alpha}^{\ast}-2}
    U_{\lambda_n,z_n}^{2_{\alpha}^{\ast}-2}w_n^2d_n^2
    +\mathcal{C}w_n^{2_{\alpha}^{\ast}}d_n^{2_{\alpha}^{\ast}}.
    \end{align*}
    Consequently,
    \begin{align}\label{epkeyiybb}
    & \int_{\mathbb{R}^N}\left(|x|^{-\alpha} \star |u_n|^{2_{\alpha}^{\ast}}\right)|u_n|^{2_{\alpha}^{\ast}} \mathrm{d}x
    \nonumber\\
    & \leq (2_{\alpha}^{\ast})^2|c_n|^{2(2_{\alpha}^{\ast}-1)}d_n^2 \int_{\mathbb{R}^N}\left(|x|^{-\alpha} \star (U_{\lambda_n,z_n}^{2_{\alpha}^{\ast}-1}w_n)\right)
    U_{\lambda_n,z_n}^{2_{\alpha}^{\ast}-1}w_n \mathrm{d}x
    \nonumber\\
    & \quad + \left[2_{\alpha}^{\ast}(2_{\alpha}^{\ast}-1)+2\kappa\right]
    |c_n|^{2(2_{\alpha}^{\ast}-1)}d_n^2 \int_{\mathbb{R}^N}\left(|x|^{-\alpha} \star U_{\lambda_n,z_n}^{2_{\alpha}^{\ast}}\right)
    U_{\lambda_n,z_n}^{2_{\alpha}^{\ast}-2}w_n^2 \mathrm{d}x
    \nonumber\\
    & \quad +c_n^{2\cdot2_{\alpha}^{\ast}}\int_{\mathbb{R}^N}\left(|x|^{-\alpha} \star U_{\lambda_n,z_n}^{2_{\alpha}^{\ast}}\right)
    U_{\lambda_n,z_n}^{2_{\alpha}^{\ast}} \mathrm{d}x
    + o(d_n^2),
    \end{align}
    thanks to
    \begin{align*}
    \int_{\mathbb{R}^N}\left(|x|^{-\alpha} \star (U_{\lambda_n,z_n}^{2_{\alpha}^{\ast}-1}w_n)\right)
    U_{\lambda_n,z_n}^{2_{\alpha}^{\ast}} \mathrm{d}x
    & = \int_{\mathbb{R}^N}\left(|x|^{-\alpha} \star U_{\lambda_n,z_n}^{2_{\alpha}^{\ast}}\right)
    U_{\lambda_n,z_n}^{2_{\alpha}^{\ast}-1}w_n \mathrm{d}x \\
    & = \mathcal{A}^{2(1-2_{\alpha}^{\ast})}\int_{\mathbb{R}^N}(-\Delta)^{\frac{s}{2}} U_{\lambda_n,z_n} (-\Delta)^{\frac{s}{2}} w_n \mathrm{d}x=0,
    \end{align*}
    and
    \begin{equation*}
    \int_{\mathbb{R}^N}\left(|x|^{-\alpha} \star U_{\lambda_n,z_n}^{2_{\alpha}^{\ast}}\right)
    U_{\lambda_n,z_n}^{2_{\alpha}^{\ast}-2}w_n^2 \mathrm{d}x
    =\int_{\mathbb{R}^N}\left(|x|^{-\alpha} \star (U_{\lambda_n,z_n}^{2_{\alpha}^{\ast}-2}w_n^2)\right)
    U_{\lambda_n,z_n}^{2_{\alpha}^{\ast}}\mathrm{d}x.
    \end{equation*}

    On the other hand, if $2_{\alpha}^{\ast}<2$, then from \eqref{uinx2pl} we have
    \begin{align*}
    |u_n|^{2_{\alpha}^{\ast}}
    &
    \leq  |c_n|^{2_{\alpha}^{\ast}}U_{\lambda_n,z_n}^{^{2_{\alpha}^{\ast}}}
    +2_{\alpha}^{\ast}|c_n|^{2_{\alpha}^{\ast}-1} U_{\lambda_n,z_n}^{2_{\alpha}^{\ast}-1}w_nd_n
    \\
    & \quad +d_n^2\left[\frac{2_{\alpha}^{\ast}(2_{\alpha}^{\ast}-1)}{2}+\kappa\right]
    \frac{(|c_nU_{\lambda_n,z_n}|+\mathcal{C}|d_nw_n|)^{2_{\alpha}^{\ast}}}
    {|c_nU_{\lambda_n,z_n}|^2+|d_nw_n|^2}|w_n|^{2},
    \end{align*}
    and hence
    \begin{align}\label{epkeyiybb2}
    &\int_{\mathbb{R}^N}\left(|x|^{-\alpha} \star |u_n|^{2_{\alpha}^{\ast}}\right)|u_n|^{2_{\alpha}^{\ast}} \mathrm{d}x
    \nonumber\\
    & \leq (2_{\alpha}^{\ast})^2|c_n|^{2(2_{\alpha}^{\ast}-1)}d_n^2 \int_{\mathbb{R}^N}\left(|x|^{-\alpha} \star (U_{\lambda_n,z_n}^{2_{\alpha}^{\ast}-1}w_n)\right)
    U_{\lambda_n,z_n}^{2_{\alpha}^{\ast}-1}w_n \mathrm{d}x
    \nonumber\\
    & \quad + \left[2_{\alpha}^{\ast}(2_{\alpha}^{\ast}-1)+2\kappa\right]
    |c_n|^{2_{\alpha}^{\ast}}d_n^2 \int_{\mathbb{R}^N}\left(|x|^{-\alpha} \star U_{\lambda_n,z_n}^{2_{\alpha}^{\ast}}\right)
    \frac{(|c_nU_{\lambda_n,z_n}|+\mathcal{C}|d_nw_n|)^{2_{\alpha}^{\ast}}}
    {|c_nU_{\lambda_n,z_n}|^2+|d_nw_n|^2}|w_n|^{2} \mathrm{d}x
    \nonumber\\
    & \quad +c_n^{2\cdot2_{\alpha}^{\ast}}\int_{\mathbb{R}^N}\left(|x|^{-\alpha} \star U_{\lambda_n,z_n}^{2_{\alpha}^{\ast}}\right)
    U_{\lambda_n,z_n}^{2_{\alpha}^{\ast}} \mathrm{d}x
    + o(d_n^2).
    \end{align}
    Since
    \begin{align*}
    &\int_{\mathbb{R}^N}\left(|x|^{-\alpha} \star U_{\lambda_n,z_n}^{2_{\alpha}^{\ast}}\right)
    \frac{(|c_nU_{\lambda_n,z_n}|+\mathcal{C}|d_nw_n|)^{2_{\alpha}^{\ast}}}
    {|c_nU_{\lambda_n,z_n}|^2+|d_nw_n|^2}|w_n|^{2} \mathrm{d}x
    \\
    & =\mathcal{A}^{2(1-2_{\alpha}^{\ast})}
    \int_{\mathbb{R}^N} U_{\lambda_n,z_n}^{2^*-2_{\alpha}^{\ast}}
    \frac{(|c_nU_{\lambda_n,z_n}|+\mathcal{C}|d_nw_n|)^{2_{\alpha}^{\ast}}}
    {|c_nU_{\lambda_n,z_n}|^2+|d_nw_n|^2}|w_n|^{2} \mathrm{d}x,
    \end{align*}
    up to translations and scalings, Lemma \ref{propcetl} yields
    \begin{align}\label{epkeyiybb2b}
    &\int_{\mathbb{R}^N}\left(|x|^{-\alpha} \star U_{\lambda_n,z_n}^{2_{\alpha}^{\ast}}\right)
    \frac{(|c_nU_{\lambda_n,z_n}|+\mathcal{C}|d_nw_n|)^{2_{\alpha}^{\ast}}}
    {|c_nU_{\lambda_n,z_n}|^2+|d_nw_n|^2}|w_n|^{2} \mathrm{d}x
    \nonumber\\
    &= |c_n|^{2_{\alpha}^{\ast}-2}\int_{\mathbb{R}^N}\left(|x|^{-\alpha} \star U_{\lambda_n,z_n}^{2_{\alpha}^{\ast}}\right)
    U_{\lambda_n,z_n}^{2_{\alpha}^{\ast}-2}w_n^2 \mathrm{d}x+o_n(1).
    \end{align}

    Now, combining \eqref{epkeyiybb},  \eqref{epkeyiybb2}  and \eqref{epkeyiybb2b} with the concavity of $t\mapsto t^{\frac{1}{2^{\ast}_{\alpha}}}$, we obtain
    \begin{footnotesize}\begin{align*}
    & \left(\int_{\mathbb{R}^N}(|x|^{-\alpha} \star |u_n|^{2_{\alpha}^{\ast}})|u_n|^{2_{\alpha}^{\ast}} \mathrm{d}x\right)^{\frac{1}{2_{\alpha}^{\ast}}}
    \\
    & \leq \left[c_n^{2\cdot2_{\alpha}^{\ast}}
    \int_{\mathbb{R}^N}\left(|x|^{-\alpha} \star U_{\lambda_n,z_n}^{2_{\alpha}^{\ast}}\right)
    U_{\lambda_n,z_n}^{2_{\alpha}^{\ast}} \mathrm{d}x
    + \frac{[2_{\alpha}^{\ast}(2_{\alpha}^{\ast}-1)+2\kappa]
    |c_n|^{2(2_{\alpha}^{\ast}-1)}d_n^2 }{\mathcal{A}^{2(2_{\alpha}^{\ast}-1)}\nu_2}
    +
    \frac{(2_{\alpha}^{\ast})^2|c_n|^{2(2_{\alpha}^{\ast}-1)}d_n^2 }{\mathcal{A}^{2(2_{\alpha}^{\ast}-1)}\tau_2}
    +o(d_n^2)\right]^{\frac{1}{2_{\alpha}^{\ast}}}
    \\
    & =\mathcal{A}^{\frac{2(1-2_{\alpha}^{\ast})}{2_{\alpha}^{\ast}}}c_n^2
    \left[\|(-\Delta)^{\frac{s}{2}} U\|^2_{2}
    + 2_{\alpha}^{\ast}c_n^{-2}
    \left(\frac{2_{\alpha}^{\ast}-1}{\nu_2}
    +\frac{2_{\alpha}^{\ast}}{\tau_2}
    +\frac{2\kappa}{2_{\alpha}^{\ast}\cdot\nu_2}\right)d_n^2
    +o(d_n^2)\right]^{\frac{1}{2_{\alpha}^{\ast}}}
    \\
    & = \mathcal{A}^{\frac{2(1-2_{\alpha}^{\ast})}{2_{\alpha}^{\ast}}}\left[c_n^2
    \|(-\Delta)^{\frac{s}{2}} U\|_{2}^{\frac{2}{2_{\alpha}^{\ast}}}
    + \|(-\Delta)^{\frac{s}{2}} U\|_{2}^{\frac{2}{2_{\alpha}^{\ast}}-2}
    \left(\frac{2_{\alpha}^{\ast}-1}{\nu_2}
    +\frac{2_{\alpha}^{\ast}}{\tau_2}
    +\frac{2\kappa}{2_{\alpha}^{\ast}\cdot\nu_2}\right)d_n^2
    +o(d_n^2)\right].
    \end{align*}\end{footnotesize}\noindent
    Therefore, combining \eqref{sgi1c} and \eqref{sgi2c} we have
    \begin{align}\label{ahnmc}
    & \|(-\Delta)^{\frac{s}{2}} u_n\|^2_{2}
    -\mathcal{S}_{\alpha}\left(\int_{\mathbb{R}^N}(|x|^{-\alpha} \star |u_n|^{2_{\alpha}^{\ast}})|u_n|^{2_{\alpha}^{\ast}} \mathrm{d}x\right)^{\frac{1}{2_{\alpha}^{\ast}}}
    \nonumber \\
    & \geq c_n^2\|(-\Delta)^{\frac{s}{2}} U\|_{2}^2
    + d_n^2
    \nonumber \\
    & \quad -\mathcal{S}_{\alpha}
    \mathcal{A}^{\frac{2(1-2_{\alpha}^{\ast})}{2_{\alpha}^{\ast}}}
    \left[c_n^2
    \|(-\Delta)^{\frac{s}{2}} U\|_{2}^{\frac{2}{2_{\alpha}^{\ast}}}
    + \|(-\Delta)^{\frac{s}{2}} U\|_{2}^{\frac{2}{2_{\alpha}^{\ast}}-2}
    \left(\frac{2_{\alpha}^{\ast}-1}{\nu_2}
    +\frac{2_{\alpha}^{\ast}}{\tau_2}
    +\frac{2\kappa}{2_{\alpha}^{\ast}\cdot\nu_2}\right)d_n^2
    +o(d_n^2)\right]
    \nonumber \\
    & = c_n^2\|(-\Delta)^{\frac{s}{2}} U\|_{2}^2
    \left(1-\mathcal{S}_{\alpha}
    \mathcal{A}^{\frac{2(1-2_{\alpha}^{\ast})}{2_{\alpha}^{\ast}}}
    \|(-\Delta)^{\frac{s}{2}} U\|_{2}^{\frac{2}{2_{\alpha}^{\ast}}-2}
    \right)
    \nonumber \\
    & \quad +\left[1-\mathcal{S}_{\alpha}
    \mathcal{A}^{\frac{2(1-2_{\alpha}^{\ast})}{2_{\alpha}^{\ast}}}
    \|(-\Delta)^{\frac{s}{2}} U\|_{2}^{\frac{2}{2_{\alpha}^{\ast}}-2}
    \left(\frac{2_{\alpha}^{\ast}-1}{\nu_2}
    +\frac{2_{\alpha}^{\ast}}{\tau_2}
    +\frac{2\kappa}{2_{\alpha}^{\ast}\cdot\nu_2}\right)
    \right]d_n^2
    +o(d_n^2)
    \nonumber \\
    & = \left[1-\left(\frac{2_{\alpha}^{\ast}-1}{\nu_2}
    +\frac{2_{\alpha}^{\ast}}{\tau_2}
    +\frac{2\kappa}{2_{\alpha}^{\ast}\cdot\nu_2}\right)
    \right]d_n^2
    +o(d_n^2),
    \end{align}
    thanks to
    {\footnotesize\begin{align*}
    \mathcal{S}_{\alpha}
    \mathcal{A}^{\frac{2(1-2_{\alpha}^{\ast})}{2_{\alpha}^{\ast}}}
    \|(-\Delta)^{\frac{s}{2}} U\|_{2}^{\frac{2}{2_{\alpha}^{\ast}}-2}
    & =\mathcal{S}_0
    \mathcal{C}_{\mathrm{HLS}}^{-\frac{1}{2_{\alpha}^{\ast}}}
    \left(\mathcal{S}_0^{-\frac{1}
    {2(2_{\alpha}^{\ast}-1)(2_{\alpha}^{\ast}-2)}}
    \mathcal{C}_{\mathrm{HLS}}^{-\frac{1}{2(2_{\alpha}^{\ast}-1)}}
    \right)^{\frac{2(1-2_{\alpha}^{\ast})}{2_{\alpha}^{\ast}}}
    \mathcal{S}_0^{\frac{N}{4s}
    \cdot\left(\frac{2}{2_{\alpha}^{\ast}}-2\right)}
    \\
    & =1.
    \end{align*}}\noindent
    Since $\kappa>0$ was arbitrary, \eqref{ahnmc} directly yields \eqref{rtnmb}.
    \end{proof}
\subsection{The spectral upper bound}\label{subsup}
    We now prove that the local spectral threshold is a strict upper bound for the global stability constant.
\begin{proof}
[\rm\textbf{Proof of Theorem \ref{thmcnsub}}]                                                                                  Following \cite{Ko22}, we consider test functions of the form
\begin{align}\label{tfsub}
f_\epsilon=U_\alpha+\epsilon \varphi,
\end{align}
where $0<\epsilon\ll 1$, and $\varphi\in (T_{U}\mathcal{M})^\bot$ is as in \eqref{efsi} with a certain spherical harmonic $\omega_2$ to be determined. Since $c_{\mathrm{NS}}\leq\mathfrak{L}(f_\epsilon)$, and
    \begin{align*}
    c^{\mathrm{spec}}_{\mathrm{NS}}
    & =\frac{2\{4s(N+1)(N+2s)+[N(N+2)-4Ns-4s^2]\alpha-(N+2-2s)\alpha^2\}}
    {(2N+2-\alpha)(N+2s)(N+2+2s)}
    \\
    & =1-\left(\frac{2_{\alpha}^{\ast}-1}{\nu_2}
    +\frac{2_{\alpha}^{\ast}}{\tau_2}\right),
    \end{align*}
    in order to prove \eqref{cnsubs}, it is sufficient to prove that
    \begin{align}\label{stisb}
    \mathfrak{L}(f_\epsilon)<1-\left(\frac{2_{\alpha}^{\ast}-1}{\nu_2}
    +\frac{2_{\alpha}^{\ast}}{\tau_2}\right).
    \end{align}
    The orthogonality relations, and the fact that $(-\Delta)^s U_\alpha=(|x|^{-\alpha}\star U_\alpha^{2_{\alpha}^{\ast}})U_\alpha^{2_{\alpha}^{\ast}-1}$, easily imply
    \begin{align*}
    \|(-\Delta)^{\frac{s}{2}} f_\epsilon\|^2_{2}
    =\|(-\Delta)^{\frac{s}{2}} U_\alpha\|^2_{2}
    +\epsilon^2\|(-\Delta)^{\frac{s}{2}} \varphi\|^2_{2},
    \end{align*}
    and
    \begin{align*}
    \int_{\mathbb{R}^N}\left(|x|^{-\alpha} \star (U_\alpha^{2_{\alpha}^{\ast}-1}\varphi)\right)
    U_\alpha^{2_{\alpha}^{\ast}} \mathrm{d}x
    & = \int_{\mathbb{R}^N}\left(|x|^{-\alpha} \star U_\alpha^{2_{\alpha}^{\ast}}\right)
    U_\alpha^{2_{\alpha}^{\ast}-1}\varphi \mathrm{d}x
    \\
    & = \int_{\mathbb{R}^N}\varphi (-\Delta)^s U_\alpha \mathrm{d}x=0.
    \end{align*}
    On the other hand, a Taylor expansion yields
    \begin{align*}
    |U_\alpha+\epsilon \varphi|^{2_{\alpha}^{\ast}}
    & =U_\alpha^{2_{\alpha}^{\ast}}+\epsilon  2_{\alpha}^{\ast} U_\alpha^{2_{\alpha}^{\ast}-1}\varphi
    +\epsilon^2 \frac{2_{\alpha}^{\ast}(2_{\alpha}^{\ast}-1)}{2} U_\alpha^{2_{\alpha}^{\ast}-2}\varphi^2
    \\
    & \quad +\epsilon^3 \frac{2_{\alpha}^{\ast}(2_{\alpha}^{\ast}-1)(2_{\alpha}^{\ast}-2)}{6} U_\alpha^{2_{\alpha}^{\ast}-3}\varphi^3
    +O(\epsilon^4 U_\alpha^{2_{\alpha}^{\ast}}).
    \end{align*}
    Since $\varphi/U_\alpha$ is bounded, the expansion is uniform after division by $U_\alpha^{2_\alpha^\ast}$ for sufficiently small $|\epsilon|$, including when $1<2_\alpha^\ast<2$. The remainder is bounded by $C\epsilon^4 U_\alpha^{2_\alpha^\ast}$, so the HLS inequality justifies the integrated expansion.
    Hence, combining \eqref{sgi1c} and \eqref{sgi2c} we have
    \begin{footnotesize}\begin{align}\label{fe4}
    \int_{\mathbb{R}^N}\left(|x|^{-\alpha} \star |f_\epsilon|^{2_{\alpha}^{\ast}}\right)|f_\epsilon|^{2_{\alpha}^{\ast}} \mathrm{d}x
    & =
    \|(-\Delta)^{\frac{s}{2}} U_\alpha\|^2_{2}
    +
    \epsilon^2 2_{\alpha}^{\ast}\left(\frac{2_{\alpha}^{\ast}-1}{\nu_2}
    +\frac{2_{\alpha}^{\ast}}{\tau_2}\right)
    \|(-\Delta)^{\frac{s}{2}} \varphi\|^2_{2}
    + o(\epsilon^3)
    \nonumber\\
    & \quad + \epsilon^3 (2_{\alpha}^{\ast})^2(2_{\alpha}^{\ast}-1) \int_{\mathbb{R}^N}\left(|x|^{-\alpha} \star \left(U_\alpha^{2_{\alpha}^{\ast}-1}\varphi\right)\right)
    U_\alpha^{2_{\alpha}^{\ast}-2}\varphi^2 \mathrm{d}x
    \nonumber\\
    & \quad + \epsilon^3 \frac{2_{\alpha}^{\ast}(2_{\alpha}^{\ast}-1)(2_{\alpha}^{\ast}-2)}{3} \int_{\mathbb{R}^N}\left(|x|^{-\alpha} \star U_\alpha^{2_{\alpha}^{\ast}}\right)
    U_\alpha^{2_{\alpha}^{\ast}-3}\varphi^3 \mathrm{d}x.
    \end{align}\end{footnotesize}\noindent
    Thus, combining with the spectral inequalities as in Proposition \ref{propevl} we have
    \begin{align}\label{nsitf}
    &\int_{\mathbb{R}^N}|(-\Delta)^{\frac{s}{2}} f_\epsilon|^2\mathrm{d}x
    -\mathcal{S}_{\alpha}\left(\int_{\mathbb{R}^N}(|x|^{-\alpha} \star |f_\epsilon|^{2_\alpha^{\ast}})|f_\epsilon|^{2_\alpha^{\ast}} \mathrm{d}x\right)^{\frac{1}{2_\alpha^{\ast}}}
    \nonumber\\ & =\epsilon^2
    \|(-\Delta)^{\frac{s}{2}} \varphi\|^2_{2}\left[
    1-\left(\frac{2_{\alpha}^{\ast}-1}{\nu_2}
    +\frac{2_{\alpha}^{\ast}}{\tau_2}\right)\right]
    +o(\epsilon^3)
    \nonumber\\
    & \quad - \epsilon^3\mathcal{S}_{\alpha}
    \|(-\Delta)^{\frac{s}{2}} U_\alpha\|_2^{\frac{2}{2^*_\alpha}-2}
    2_{\alpha}^{\ast}(2_{\alpha}^{\ast}-1) \int_{\mathbb{R}^N}\left(|x|^{-\alpha} \star \left(U_\alpha^{2_{\alpha}^{\ast}-1}\varphi\right)\right)
    U_\alpha^{2_{\alpha}^{\ast}-2}\varphi^2 \mathrm{d}x
    \nonumber\\
    & \quad-\epsilon^3\mathcal{S}_{\alpha}
    \|(-\Delta)^{\frac{s}{2}} U_\alpha\|_2^{\frac{2}{2^*_\alpha}-2}
    \frac{(2_{\alpha}^{\ast}-1)(2_{\alpha}^{\ast}-2)}{3} \int_{\mathbb{R}^N}\left(|x|^{-\alpha} \star U_\alpha^{2_{\alpha}^{\ast}}\right)
    U_\alpha^{2_{\alpha}^{\ast}-3}\varphi^3 \mathrm{d}x.
    \end{align}
    From \cite{Ko22} we know that for $\epsilon>0$ sufficiently small, the infimum $\inf_{v\in \mathcal{M}}\|(-\Delta)^{\frac{s}{2}} (U_\alpha+\epsilon\varphi-v)\|_2^2$ is in fact attained by $U_\alpha$. Hence,
    \begin{align*}
    \mathrm{dist}(f_\epsilon,\mathcal{M})^2=\inf_{v\in \mathcal{M}}\|(-\Delta)^{\frac{s}{2}} (U_\alpha+\epsilon\varphi-v)\|_2^2
    =\epsilon^2\|(-\Delta)^{\frac{s}{2}} \varphi\|_2^2.
    \end{align*}
    Thus, the above expansions yield, for $\epsilon>0$ sufficiently small, the desired strict inequality \eqref{stisb} provided we can choose $\omega_2$ in a way such that
    {\footnotesize\begin{align}\label{nsitfc}
    \frac{2_{\alpha}^{\ast}-2}{3} \int_{\mathbb{R}^N}\left(|x|^{-\alpha} \star U_\alpha^{2_{\alpha}^{\ast}}\right)
    U_\alpha^{2_{\alpha}^{\ast}-3}\varphi^3 \mathrm{d}x
    +
    2_{\alpha}^{\ast} \int_{\mathbb{R}^N}\left(|x|^{-\alpha} \star \left(U_\alpha^{2_{\alpha}^{\ast}-1}\varphi\right)\right)
    U_\alpha^{2_{\alpha}^{\ast}-2}\varphi^2 \mathrm{d}x
    >0.
    \end{align}}\noindent

    We distinguish three cases according to the sign of the cubic coefficient. In the first two cases, we verify \eqref{nsitfc}; in the third, this coefficient vanishes and a fourth-order expansion is needed.

\vspace{.2cm}

\noindent{\bfseries Case 1: $(4s-\alpha)(2N+2-\alpha)
    +3\alpha(\alpha+2)>0$.}

    In order to achieve \eqref{nsitfc}, we make the choice
    \begin{align}\label{c1}
    \varphi(x)=\rho^{N-2s}(x) \omega_2(\mathcal{P}x),
    \end{align}
    where
    \begin{align*}
    \omega_2(\xi)=\xi_1\xi_2+\xi_1\xi_3+\xi_2\xi_3,
    \end{align*}
    which is clearly a spherical harmonic of degree $k=2$. Note that
    \begin{align*}
    \int_{\mathbb{S}^N}\omega_2^3\mathrm{d}\xi
    & = 6\int_{\mathbb{S}^N}\xi_1^2\xi_2^2\xi_3^2 \mathrm{d}\xi
    + \int_{\mathbb{S}^N}\left(\xi_1^3\xi_2^3
    +\xi_1^3\xi_3^3
    +\xi_2^3\xi_3^3 \right)\mathrm{d}\xi
    \\
    &\quad +3\int_{\mathbb{S}^N}\left(\xi_1\xi_2^2\xi_3^3
    +\xi_1\xi_2^3\xi_3^2
    +\xi_1^2\xi_2\xi_3^3
    +\xi_1^3\xi_2^2\xi_3
    +\xi_1^3\xi_2\xi_3^2
    +\xi_1^2\xi_2^3\xi_3\right)\mathrm{d}\xi
    \\
    & = 6\int_{\mathbb{S}^N}\xi_1^2\xi_2^2\xi_3^2 \mathrm{d}\xi>0.
    \end{align*}
    Therefore,
    \begin{footnotesize}\begin{align}\label{nsitf1}
    \int_{\mathbb{R}^N}\left(|x|^{-\alpha} \star U_\alpha^{2_{\alpha}^{\ast}}\right)
    U_\alpha^{2_{\alpha}^{\ast}-3}\varphi^3 \mathrm{d}x
    & =\mathcal{A}^{-1}\int_{\mathbb{R}^N}U^{2^{\ast}-3}\varphi^3 \mathrm{d}x
    \nonumber\\
    & = \mathcal{A}^{-1}
    \left[2^{\frac{N-2s}{2}}\left(\frac{\Gamma\left((N+2s)/2\right)}
    {\Gamma\left((N-2s)/2\right)}
    \right)^{\frac{N-2s}{4s}}2^{-\frac{N-2s}{2}}\right]^{2^{\ast}-3}
    \int_{\mathbb{R}^N}\rho^{2N}(x)
    \omega_2^3\mathrm{d}x
    \nonumber\\
    & = 6\mathcal{A}^{-1}
    \left(\frac{\Gamma\left((N+2s)/2\right)}
    {\Gamma\left((N-2s)/2\right)}
    \right)^{\frac{6s-N}{4s}}
    \int_{\mathbb{S}^N}\xi_1^2\xi_2^2\xi_3^2 \mathrm{d}\xi,
    \end{align}
    \end{footnotesize}
    where $U_\alpha(x)= \mathcal{A}U(x)$ is given in \eqref{defU}. Meanwhile, from \eqref{PxPy} we have
    \begin{align*}
    &\int_{\mathbb{R}^N}\left(|x|^{-\alpha} \star \left(U_\alpha^{2_{\alpha}^{\ast}-1}\varphi\right)\right)
    U_\alpha^{2_{\alpha}^{\ast}-2}\varphi^2 \mathrm{d}x
    \nonumber \\
    & = \int_{\mathbb{R}^N}\int_{\mathbb{R}^N}
    \frac{U_\alpha^{2_{\alpha}^{\ast}-1}(y)\varphi(y) \rho^\alpha(y)
    U_\alpha^{2_{\alpha}^{\ast}-2}(x)\varphi^2(x) \rho^\alpha(x)}
    {|\mathcal{P}y-\mathcal{P}x|^{\alpha}}
    \mathrm{d}y\mathrm{d}x
    \nonumber \\
    & = \int_{\mathbb{R}^N}\int_{\mathbb{S}^N}
    \frac{U_\alpha^{2_{\alpha}^{\ast}-1}(\mathcal{P}^{-1}\eta)
    \varphi(\mathcal{P}^{-1}\eta) \rho^{\alpha-2N}(\mathcal{P}^{-1}\eta)
    U_\alpha^{2_{\alpha}^{\ast}-2}(x)
    \varphi^2(x) \rho^{\alpha}(x)}
    {|\eta-\mathcal{P}x|^{\alpha}}
    \mathrm{d}\eta\mathrm{d}x
    \nonumber\\
    & = \mathcal{B}^{2\cdot2_{\alpha}^{\ast}-3}
    \int_{\mathbb{R}^N}\int_{\mathbb{S}^N}
    \frac{\varphi(\mathcal{P}^{-1}\eta) \rho^{(N-2s)(2_{\alpha}^{\ast}-1)+\alpha-2N}(\mathcal{P}^{-1}\eta)
    \varphi^2(x) \rho^{(N-2s)(2_{\alpha}^{\ast}-2)+\alpha}(x)}
    {|\eta-\mathcal{P}x|^{\alpha}}
    \mathrm{d}\eta\mathrm{d}x
    \nonumber\\
    & = \mathcal{B}^{2\cdot2_{\alpha}^{\ast}-3}
    \int_{\mathbb{R}^N}\int_{\mathbb{S}^N}
    \frac{\varphi(\mathcal{P}^{-1}\eta) \rho^{2s-N}(\mathcal{P}^{-1}\eta)
    \varphi^2(x) \rho^{4s}(x)}
    {|\eta-\mathcal{P}x|^{\alpha}}
    \mathrm{d}\eta\mathrm{d}x
    \nonumber\\
    & = \mathcal{B}^{2\cdot2_{\alpha}^{\ast}-3}
    \int_{\mathbb{R}^N}\int_{\mathbb{S}^N}
    \frac{\omega_2(\eta)
    \varphi^2(x) \rho^{4s}(x)}
    {|\eta-\mathcal{P}x|^{\alpha}}
    \mathrm{d}\eta\mathrm{d}x,
    \end{align*}
    where $\mathcal{B}=\left(\frac{\Gamma\left((N+2s)/2\right)}
    {\Gamma\left((N-2s)/2\right)}
    \right)^{\frac{N-2s}{4s}}\mathcal{A}$. Then from the Funk-Hecke formula \eqref{FHf} we get
    \begin{align}\label{nsitf2c}
    \int_{\mathbb{R}^N}\left(|x|^{-\alpha} \star \left(U_\alpha^{2_{\alpha}^{\ast}-1}\varphi\right)\right)
    U_\alpha^{2_{\alpha}^{\ast}-2}\varphi^2 \mathrm{d}x
    & = \mathcal{B}^{2\cdot2_{\alpha}^{\ast}-3}
    \mu_2(\alpha)
    \int_{\mathbb{R}^N}\omega_2(\mathcal{P}x)
    \varphi^2(x) \rho^{4s}(x)\mathrm{d}x
    \nonumber \\
    & = \mathcal{B}^{2\cdot2_{\alpha}^{\ast}-3}
    \mu_2(\alpha)
    \int_{\mathbb{S}^N}\omega_2(\xi)
    \varphi^2(\xi) \rho^{4s-2N}(\xi)\mathrm{d}\xi
    \nonumber \\
    & = \mathcal{B}^{2\cdot2_{\alpha}^{\ast}-3}
    \mu_2(\alpha)
    \int_{\mathbb{S}^N}\omega_2 \omega_2^2\mathrm{d}\xi
    \nonumber \\
    & = 6\mathcal{B}^{2\cdot2_{\alpha}^{\ast}-3}
    \mu_2(\alpha)\int_{\mathbb{S}^N}\xi_1^2\xi_2^2\xi_3^2 \mathrm{d}\xi.
    \end{align}
    To sum up, combining with \eqref{nsitf1} and \eqref{nsitf2c},
    \begin{footnotesize}\begin{align*}
    & \frac{2_{\alpha}^{\ast}-2}{3} \int_{\mathbb{R}^N}\left(|x|^{-\alpha} \star U_\alpha^{2_{\alpha}^{\ast}}\right)
    U_\alpha^{2_{\alpha}^{\ast}-3}\varphi^3 \mathrm{d}x
    +
    2_{\alpha}^{\ast} \int_{\mathbb{R}^N}\left(|x|^{-\alpha} \star \left(U_\alpha^{2_{\alpha}^{\ast}-1}\varphi\right)\right)
    U_\alpha^{2_{\alpha}^{\ast}-2}\varphi^2 \mathrm{d}x
    \nonumber\\
    & = \left\{\frac{2_{\alpha}^{\ast}-2}{3} \mathcal{A}^{-1}
    \left(\frac{\Gamma\left((N+2s)/2\right)}
    {\Gamma\left((N-2s)/2\right)}
    \right)^{\frac{6s-N}{4s}}
    +2_{\alpha}^{\ast}\mathcal{B}^{2\cdot2_{\alpha}^{\ast}-3}
    \mu_2(\alpha)\right\}\cdot 6\int_{\mathbb{S}^N}\xi_1^2\xi_2^2\xi_3^2 \mathrm{d}\xi
    \nonumber\\
    & = \Bigg\{\frac{2_{\alpha}^{\ast}-2}{3} \mathcal{A}^{-1}
    \left(\frac{\Gamma\left((N+2s)/2\right)}
    {\Gamma\left((N-2s)/2\right)}
    \right)^{\frac{6s-N}{4s}}
    \nonumber\\
    &\qquad+2_{\alpha}^{\ast}\mathcal{A}^{\frac{N+6s-2\alpha}{N-2s}}
    \left(\frac{\Gamma\left((N+2s)/2\right)}
    {\Gamma\left((N-2s)/2\right)}
    \right)^{\frac{N+6s-2\alpha}{4s}}
    \frac{2^{N-\alpha}\pi^{\frac{N}{2}}(\alpha+2)\alpha
    \Gamma(\frac{N-\alpha}{2})}
    {(2N+2-\alpha)(2N-\alpha)\Gamma(\frac{2N-\alpha}{2})}\Bigg\}
    \cdot 6\int_{\mathbb{S}^N}\xi_1^2\xi_2^2\xi_3^2 \mathrm{d}\xi
    \nonumber\\
    & = \left\{\frac{2_{\alpha}^{\ast}-2}{3} \left(\frac{\Gamma\left((N+2s)/2\right)}
    {\Gamma\left((N-2s)/2\right)}
    \right)^{\frac{\alpha-N}{2s}}
    +
    \mathcal{A}^{\frac{2(N+2s-\alpha)}{N-2s}}
    \frac{2_{\alpha}^{\ast}\cdot 2^{N-\alpha}\pi^{\frac{N}{2}}(\alpha+2)\alpha
    \Gamma(\frac{N-\alpha}{2})}
    {(2N+2-\alpha)(2N-\alpha)\Gamma(\frac{2N-\alpha}{2})}\right\}
    \nonumber\\
    &\quad\times 6\mathcal{A}^{-1}
    \left(\frac{\Gamma\left((N+2s)/2\right)}
    {\Gamma\left((N-2s)/2\right)}
    \right)^{\frac{N+6s-2\alpha}{4s}}
    \int_{\mathbb{S}^N}\xi_1^2\xi_2^2\xi_3^2 \mathrm{d}\xi
    \nonumber\\
    & = \frac{(4s-\alpha)(2N+2-\alpha)
    +3\alpha(\alpha+2)}
    {(2N+2-\alpha)(N-2s)}
    \cdot 2\mathcal{A}^{-1}  \left(\frac{\Gamma\left((N+2s)/2\right)}
    {\Gamma\left((N-2s)/2\right)}
    \right)^{\frac{6s-N}{4s}}
    \int_{\mathbb{S}^N}\xi_1^2\xi_2^2\xi_3^2 \mathrm{d}\xi,
    \end{align*}\end{footnotesize}\noindent
    thanks to \eqref{scs0}, \eqref{defhlsbc} and \eqref{defU} imply
    \begin{align*}
    \mathcal{A}^{\frac{2(N+2s-\alpha)}{N-2s}}
    =\mathcal{S}_0^{-\frac{N-\alpha}{2s}}
    \mathcal{C}_{\mathrm{HLS}}^{-1}
    =\frac{\Gamma(\frac{2N-\alpha}{2})}
    {2^{N-\alpha}\pi^{\frac{N}{2}}
    \left(\frac{\Gamma\left((N+2s)/2\right)}{\Gamma\left((N-2s)/2\right)}
    \right)^{\frac{N-\alpha}{2s}}\Gamma(\frac{N-\alpha}{2})}.
    \end{align*}
    Proving \eqref{nsitfc} is equivalent to $
    (4s-\alpha)(2N+2-\alpha)
    +3\alpha(\alpha+2)>0$, thus the desired strict inequality \eqref{stisb} holds.

\vspace{.2cm}

\noindent{\bfseries Case 2: $(4s-\alpha)(2N+2-\alpha)
    +3\alpha(\alpha+2)<0$.}

    To achieve \eqref{nsitfc}, we also choose
    \begin{align}\label{c2}
    \varphi(x)=-\rho^{N-2s}(x) \omega_2(\mathcal{P}x),\quad \mbox{with}\ \omega_2(\xi)=\xi_1\xi_2+\xi_1\xi_3+\xi_2\xi_3.
    \end{align}
    Then, as in Case 1, we have
    \begin{align*}
    & \frac{2_{\alpha}^{\ast}-2}{3} \int_{\mathbb{R}^N}\left(|x|^{-\alpha} \star U_\alpha^{2_{\alpha}^{\ast}}\right)
    U_\alpha^{2_{\alpha}^{\ast}-3}\varphi^3 \mathrm{d}x
    +
    2_{\alpha}^{\ast} \int_{\mathbb{R}^N}\left(|x|^{-\alpha} \star \left(U_\alpha^{2_{\alpha}^{\ast}-1}\varphi\right)\right)
    U_\alpha^{2_{\alpha}^{\ast}-2}\varphi^2 \mathrm{d}x
    \\
    & = -\frac{(4s-\alpha)(2N+2-\alpha)
    +3\alpha(\alpha+2)}
    {(2N+2-\alpha)(N-2s)}
    \cdot 2\mathcal{A}^{-1}  \left(\frac{\Gamma\left((N+2s)/2\right)}
    {\Gamma\left((N-2s)/2\right)}
    \right)^{\frac{6s-N}{4s}}
    \int_{\mathbb{S}^N}\xi_1^2\xi_2^2\xi_3^2 \mathrm{d}\xi,
    \end{align*}
    Thus, in this case, proving \eqref{nsitfc} is equivalent to $
    (4s-\alpha)(2N+2-\alpha)
    +3\alpha(\alpha+2)<0$.

\vspace{.2cm}

\noindent{\bfseries Case 3: $(4s-\alpha)(2N+2-\alpha)+3\alpha(\alpha+2)=0$.}

    In this case, we choose $\varphi$ as in \eqref{c1}. The computations in Case 1 show that the coefficient of $\epsilon^3$ in \eqref{fe4} vanishes. Thus, in order to achieve \eqref{stisb}, we need to expand the nonlocal term to fourth order. Note that
    \begin{align*}
    \frac{\varphi(x)}{U_\alpha(x)}=\mathcal{B}^{-1}\omega_2(\mathcal{P}x)
    \end{align*}
    is bounded. For $\epsilon>0$ sufficiently small, $U_\alpha+\epsilon\varphi\geq U_\alpha/2$. Hence, Taylor's formula yields
    \begin{align*}
    |U_\alpha+\epsilon\varphi|^{2_{\alpha}^{\ast}}
    &=U_\alpha^{2_{\alpha}^{\ast}}+\epsilon 2_{\alpha}^{\ast} U_\alpha^{2_{\alpha}^{\ast}-1}\varphi
    +\epsilon^2\frac{2_{\alpha}^{\ast}(2_{\alpha}^{\ast}-1)}{2}U_\alpha^{2_{\alpha}^{\ast}-2}\varphi^2\\
    &\quad+\epsilon^3\frac{2_{\alpha}^{\ast}(2_{\alpha}^{\ast}-1)(2_{\alpha}^{\ast}-2)}{6}U_\alpha^{2_{\alpha}^{\ast}-3}\varphi^3\\
    &\quad+\epsilon^4\frac{2_{\alpha}^{\ast}(2_{\alpha}^{\ast}-1)(2_{\alpha}^{\ast}-2)(2_{\alpha}^{\ast}-3)}{24}U_\alpha^{2_{\alpha}^{\ast}-4}\varphi^4
    +O(\epsilon^5 U_\alpha^{2_{\alpha}^{\ast}}).
    \end{align*}
    The remainder is uniform after division by $U_\alpha^{2_{\alpha}^{\ast}}$. By the HLS inequality, the integrated remainder is $O(\epsilon^5)$. Using the symmetry of the convolution kernel and the vanishing of the cubic coefficient, we obtain
    \begin{align*}
    &\int_{\mathbb{R}^N}(|x|^{-\alpha}\star |f_\epsilon|^{2_{\alpha}^{\ast}})|f_\epsilon|^{2_{\alpha}^{\ast}}\mathrm{d}x\\
    &=\|(-\Delta)^{\frac{s}{2}} U_\alpha\|_2^2+\epsilon^2 2_{\alpha}^{\ast}\left(\frac{2_{\alpha}^{\ast}-1}{\nu_2}+\frac{2_{\alpha}^{\ast}}{\tau_2}\right)\|(-\Delta)^{\frac{s}{2}}\varphi\|_2^2\\
    &\quad+\epsilon^4\frac{2_{\alpha}^{\ast}(2_{\alpha}^{\ast}-1)(2_{\alpha}^{\ast}-2)(2_{\alpha}^{\ast}-3)}{12}\int_{\mathbb{R}^N}\left(|x|^{-\alpha}\star (U_\alpha^{2_{\alpha}^{\ast}})\right)U_\alpha^{2_{\alpha}^{\ast}-4}\varphi^4\mathrm{d}x\\
    &\quad+\epsilon^4\frac{(2_{\alpha}^{\ast})^2(2_{\alpha}^{\ast}-1)(2_{\alpha}^{\ast}-2)}{3}\int_{\mathbb{R}^N}\left(|x|^{-\alpha}\star (U_\alpha^{2_{\alpha}^{\ast}-1}\varphi)\right)U_\alpha^{2_{\alpha}^{\ast}-3}\varphi^3\mathrm{d}x\\
    &\quad+\epsilon^4\frac{(2_{\alpha}^{\ast})^2(2_{\alpha}^{\ast}-1)^2}{4}\int_{\mathbb{R}^N}\left(|x|^{-\alpha}\star (U_\alpha^{2_{\alpha}^{\ast}-2}\varphi^2)\right)U_\alpha^{2_{\alpha}^{\ast}-2}\varphi^2\mathrm{d}x+o(\epsilon^4).
    \end{align*}
    On the other hand, using \eqref{PxPy}, $U_\alpha=\mathcal{B}\rho^{N-2s}$ and $(N-2s)2_{\alpha}^{\ast}+\alpha=2N$, we have
    \begin{align*}
    \int_{\mathbb{R}^N}\left(|x|^{-\alpha}\star (U_\alpha^{2_{\alpha}^{\ast}})\right)U_\alpha^{2_{\alpha}^{\ast}-4}\varphi^4\mathrm{d}x&=\mathcal{B}^{2\cdot 2_{\alpha}^{\ast}-4}\mu_0(\alpha)\int_{\mathbb{S}^N}\omega_2^4\mathrm{d}\xi,\\
    \int_{\mathbb{R}^N}\left(|x|^{-\alpha}\star (U_\alpha^{2_{\alpha}^{\ast}-1}\varphi)\right)U_\alpha^{2_{\alpha}^{\ast}-3}\varphi^3\mathrm{d}x&=\mathcal{B}^{2\cdot 2_{\alpha}^{\ast}-4}\mu_2(\alpha)\int_{\mathbb{S}^N}\omega_2^4\mathrm{d}\xi,\\
    \int_{\mathbb{R}^N}\left(|x|^{-\alpha}\star (U_\alpha^{2_{\alpha}^{\ast}-2}\varphi^2)\right)U_\alpha^{2_{\alpha}^{\ast}-2}\varphi^2\mathrm{d}x&=\mathcal{B}^{2\cdot 2_{\alpha}^{\ast}-4}\int_{\mathbb{S}^N}\int_{\mathbb{S}^N}\frac{\omega_2^2(\xi)\omega_2^2(\eta)}{|\xi-\eta|^\alpha}\mathrm{d}\xi\mathrm{d}\eta.
    \end{align*}
    Here the first two identities follow from \eqref{FHf}, since the constant function and $\omega_2$ are spherical harmonics of degrees zero and two, respectively. Moreover, testing \eqref{ele} with $U_\alpha$ and the two
eigenvalue problems \eqref{Pwhlep} and \eqref{Pwhlep2} with $\varphi$, respectively, and then using the
stereographic projection together with the
Funk--Hecke formula, we obtain
    \begin{align*}
    \|(-\Delta)^{\frac{s}{2}} U_\alpha\|_2^2&=\mathcal{B}^{2\cdot 2_{\alpha}^{\ast}}\mu_0(\alpha)|\mathbb{S}^N|,\\
    \left(\frac{2_{\alpha}^{\ast}-1}{\nu_2}+\frac{2_{\alpha}^{\ast}}{\tau_2}\right)\|(-\Delta)^{\frac{s}{2}}\varphi\|_2^2
    &=\mathcal{B}^{2\cdot 2_{\alpha}^{\ast}-2}\left[(2_{\alpha}^{\ast}-1)\mu_0(\alpha)+2_{\alpha}^{\ast}\mu_2(\alpha)\right]\int_{\mathbb{S}^N}\omega_2^2\mathrm{d}\xi.
    \end{align*}
    By the explicit formula for $\mu_2(\alpha)/\mu_0(\alpha)$, we have
    \begin{align*}
    \frac{2_{\alpha}^{\ast}-2}{3}+2_{\alpha}^{\ast}\frac{\mu_2(\alpha)}{\mu_0(\alpha)}
    &=\frac{(4s-\alpha)(2N+2-\alpha)+3\alpha(\alpha+2)}{3(N-2s)(2N+2-\alpha)}=0.
    \end{align*}
    Consequently,
    \begin{align*}
    2_{\alpha}^{\ast}\mu_2(\alpha)=\frac{2-2_{\alpha}^{\ast}}{3}\mu_0(\alpha)\quad\mbox{and}\quad 1<2_{\alpha}^{\ast}<2.
    \end{align*}
    Combining the above identities, we obtain
    \begin{align*}
    &\int_{\mathbb{R}^N}(|x|^{-\alpha}\star |f_\epsilon|^{2_{\alpha}^{\ast}})|f_\epsilon|^{2_{\alpha}^{\ast}}\mathrm{d}x\\
    &=\|(-\Delta)^{\frac{s}{2}} U_\alpha\|_2^2+\epsilon^2\frac{2_{\alpha}^{\ast}(2\cdot 2_{\alpha}^{\ast}-1)}{3}\mathcal{B}^{2\cdot 2_{\alpha}^{\ast}-2}\mu_0(\alpha)\int_{\mathbb{S}^N}\omega_2^2\mathrm{d}\xi\\
    &\quad+\epsilon^4\frac{2_{\alpha}^{\ast}(2_{\alpha}^{\ast}-1)(2-2_{\alpha}^{\ast})(2_{\alpha}^{\ast}+1)}{36}\mathcal{B}^{2\cdot 2_{\alpha}^{\ast}-4}\mu_0(\alpha)\int_{\mathbb{S}^N}\omega_2^4\mathrm{d}\xi\\
    &\quad+\epsilon^4\frac{(2_{\alpha}^{\ast})^2(2_{\alpha}^{\ast}-1)^2}{4}\mathcal{B}^{2\cdot 2_{\alpha}^{\ast}-4}\int_{\mathbb{S}^N}\int_{\mathbb{S}^N}\frac{\omega_2^2(\xi)\omega_2^2(\eta)}{|\xi-\eta|^\alpha}\mathrm{d}\xi\mathrm{d}\eta
    +o(\epsilon^4),
    \end{align*}
    where we used the identity
    \begin{align*}
    \frac{(2_{\alpha}^{\ast}-2)(2_{\alpha}^{\ast}-3)}{12}-\frac{(2_{\alpha}^{\ast}-2)^2}{9}
    =\frac{(2-2_{\alpha}^{\ast})(2_{\alpha}^{\ast}+1)}{36}.
    \end{align*}
    Expanding the power $1/2_{\alpha}^{\ast}$ and using $\mathcal{S}_\alpha(\|(-\Delta)^{\frac{s}{2}} U_\alpha\|_2^2)^{1/2_{\alpha}^{\ast}}=\|(-\Delta)^{\frac{s}{2}} U_\alpha\|_2^2$, we deduce
    \begin{align*}
    &\mathcal{S}_\alpha\left(\int_{\mathbb{R}^N}(|x|^{-\alpha}\star |f_\epsilon|^{2_{\alpha}^{\ast}})|f_\epsilon|^{2_{\alpha}^{\ast}}\mathrm{d}x\right)^{1/2_{\alpha}^{\ast}}\\
    &=\|(-\Delta)^{\frac{s}{2}} U_\alpha\|_2^2+\epsilon^2\left(\frac{2_{\alpha}^{\ast}-1}{\nu_2}+\frac{2_{\alpha}^{\ast}}{\tau_2}\right)\|(-\Delta)^{\frac{s}{2}}\varphi\|_2^2\\
    &\quad+\epsilon^4\mathcal{B}^{2\cdot 2_{\alpha}^{\ast}-4}\frac{(2_{\alpha}^{\ast}-1)(2-2_{\alpha}^{\ast})(2_{\alpha}^{\ast}+1)}{36}\mu_0(\alpha)\int_{\mathbb{S}^N}\omega_2^4\mathrm{d}\xi\\
    &\quad+\epsilon^4\mathcal{B}^{2\cdot 2_{\alpha}^{\ast}-4}\frac{2_{\alpha}^{\ast}(2_{\alpha}^{\ast}-1)^2}{4}\int_{\mathbb{S}^N}\int_{\mathbb{S}^N}\frac{\omega_2^2(\xi)\omega_2^2(\eta)}{|\xi-\eta|^\alpha}\mathrm{d}\xi\mathrm{d}\eta\\
    &\quad-\epsilon^4\mathcal{B}^{2\cdot 2_{\alpha}^{\ast}-4}\frac{(2_{\alpha}^{\ast}-1)(2\cdot 2_{\alpha}^{\ast}-1)^2}{18}\frac{\mu_0(\alpha)}{|\mathbb{S}^N|}\left(\int_{\mathbb{S}^N}\omega_2^2\mathrm{d}\xi\right)^2
    +o(\epsilon^4),
    \end{align*}
    thanks to
    \begin{align*}
(b+c\epsilon^2+d\epsilon^4+o(\epsilon^4))^q
& =(b+c\epsilon^2)^q+q(b+c\epsilon^2)^{q-1}d\epsilon^4+o(\epsilon^4)\\
& = b^q+qb^{q-1}c\epsilon^2+\frac{q(q-1)}{2}b^{q-2}c^2\epsilon^4
+qb^{q-1}d\epsilon^4+o(\epsilon^4),
\end{align*}
    Note that
    \begin{align*}
    \frac{(2_{\alpha}^{\ast}-1)(2\cdot 2_{\alpha}^{\ast}-1)^2}{18}
    =\frac{(2_{\alpha}^{\ast}-1)(2-2_{\alpha}^{\ast})(2_{\alpha}^{\ast}+1)}{36}+\frac{2_{\alpha}^{\ast}(2_{\alpha}^{\ast}-1)^2}{4}.
    \end{align*}
    Thus, by the energy and distance identities established above, we obtain
    \begin{footnotesize}\begin{align}\label{eq:case3-fourth}
    \mathfrak{L}(f_\epsilon)
    &=1-\left(\frac{2_{\alpha}^{\ast}-1}{\nu_2}+\frac{2_{\alpha}^{\ast}}{\tau_2}\right)\nonumber\\
    &\quad-\frac{\epsilon^2\mathcal{B}^{2\cdot 2_{\alpha}^{\ast}-4}\mu_0(\alpha)}{\|(-\Delta)^{\frac{s}{2}}\varphi\|_2^2}
    \frac{(2_{\alpha}^{\ast}-1)(2-2_{\alpha}^{\ast})(2_{\alpha}^{\ast}+1)}{36}
    \left[\int_{\mathbb{S}^N}\omega_2^4\mathrm{d}\xi-\frac{1}{|\mathbb{S}^N|}\left(\int_{\mathbb{S}^N}\omega_2^2\mathrm{d}\xi\right)^2\right]\nonumber\\
    &\quad-\frac{\epsilon^2\mathcal{B}^{2\cdot 2_{\alpha}^{\ast}-4}}{\|(-\Delta)^{\frac{s}{2}}\varphi\|_2^2}\frac{2_{\alpha}^{\ast}(2_{\alpha}^{\ast}-1)^2}{4}
    \left[\int_{\mathbb{S}^N}\int_{\mathbb{S}^N}\frac{\omega_2^2(\xi)\omega_2^2(\eta)}{|\xi-\eta|^\alpha}\mathrm{d}\xi\mathrm{d}\eta-\frac{\mu_0(\alpha)}{|\mathbb{S}^N|}\left(\int_{\mathbb{S}^N}\omega_2^2\mathrm{d}\xi\right)^2\right]+O(\epsilon^3).
    \end{align}
    \end{footnotesize}\noindent
    By the strict Cauchy--Schwarz inequality,
    \begin{align*}
    \int_{\mathbb{S}^N}\omega_2^4\mathrm{d}\xi-\frac{1}{|\mathbb{S}^N|}\left(\int_{\mathbb{S}^N}\omega_2^2\mathrm{d}\xi\right)^2>0,
    \end{align*}
    since $\omega_2^2$ is not constant on $\mathbb{S}^N$. Furthermore, let
\begin{align}\label{defg}
g(\xi)=\omega_2^2(\xi)
-\frac{1}{|\mathbb{S}^N|}
\int_{\mathbb{S}^N}\omega_2^2(\zeta)\,\mathrm{d}\zeta.
\end{align}
By construction,
\[
\int_{\mathbb{S}^N}g(\xi)\,\mathrm{d}\xi=0,
\qquad g\not\equiv 0.
\]
For our particular choice of $\omega_2$, the harmonic
decomposition of $\omega_2^2$ can be made explicit. Let
\[
 P_2(x)=x_1x_2+x_1x_3+x_2x_3,
 \qquad x\in\mathbb{R}^{N+1}.
\]
Then $\Delta P_2=0$ and $\omega_2=P_2|_{\mathbb{S}^N}$.
By homogeneity, we have
$P_2(x)=|x|^2\omega_2(x/|x|)$ for $x\neq0$.
By the classical Fischer decomposition
(see \cite[Theorem 2.18]{AH12}),
the homogeneous polynomial $P_2^2$ of degree $4$
admits the unique decomposition
\[
 P_2^2(x)=H_4(x)+|x|^2H_2(x)+|x|^4H_0,
\]
where $H_k$ is a homogeneous harmonic polynomial
of degree $k$ for $k=0,2,4$.

To determine these polynomials explicitly, we first compute
\begin{align*}
 \Delta(P_2^2)
 &=2|\nabla P_2|^2
 =4(x_1^2+x_2^2+x_3^2+P_2),\\
 \Delta^2(P_2^2)&=24.
\end{align*}
We claim that
\begin{align*}
 H_0&=\frac{3}{(N+1)(N+3)},\\
 H_2(x)&=\frac{2}{N+5}
 \left(x_1^2+x_2^2+x_3^2+P_2(x)
 -\frac{3}{N+1}|x|^2\right),\\
 H_4(x)&=P_2^2(x)-\frac{2|x|^2}{N+5}
 \left(x_1^2+x_2^2+x_3^2+P_2(x)\right)
 +\frac{3|x|^4}{(N+3)(N+5)}.
\end{align*}
Indeed, these polynomials are homogeneous of degrees
$0$, $2$, and $4$, respectively, and satisfy
\[
 P_2^2(x)=H_4(x)+|x|^2H_2(x)+|x|^4H_0.
\]
Clearly, $\Delta H_0=0$.
Moreover, using $\Delta P_2=0$ and
$\Delta |x|^2=2(N+1)$, we obtain
\[
 \Delta H_2
 =\frac{2}{N+5}
 \left(6-\frac{3}{N+1}\cdot2(N+1)\right)=0.
\]
Since $H_2$ is homogeneous of degree $2$, Euler's
identity gives
\[
 x\cdot\nabla H_2(x)
 =\left.\frac{\mathrm{d}}{\mathrm{d}t}
 H_2(tx)\right|_{t=1}
 =\left.\frac{\mathrm{d}}{\mathrm{d}t}
 t^2H(x)\right|_{t=1}
 =2H_2(x).
\]
Consequently,
\begin{align*}
 \Delta(|x|^2H_2)
 =2(N+1)H_2+4x\cdot\nabla H_2
   +|x|^2\Delta H_2=2(N+5)H_2.
\end{align*}
Together with the identity
$\Delta |x|^4=4(N+3)|x|^2$, this yields
\begin{align*}
 \Delta H_4
 &=\Delta(P_2^2)-\Delta(|x|^2H_2)
   -\Delta(|x|^4H_0)\\
 &=\Delta(P_2^2)-2(N+5)H_2
   -4(N+3)|x|^2H_0\\
 &=0.
\end{align*}
Thus, by the uniqueness of the Fischer decomposition,
the above expressions give the desired harmonic
components of $P_2^2$.
Thus $H_k$ is a homogeneous harmonic polynomial of degree $k$
for $k=0,2,4$. Restricting the decomposition to $\mathbb{S}^N$ gives
\[
\omega_2^2=h_4+h_2+h_0,
\qquad h_k=H_k|_{\mathbb{S}^N}\in\mathcal{H}_k^{N+1},
\quad k=0,2,4.
\]
By the orthogonality of spherical harmonics of different degrees,
$h_2$ and $h_4$ have zero mean. Consequently,
\begin{align}\label{defg2}
h_0=\frac{1}{|\mathbb{S}^N|}
\int_{\mathbb{S}^N}\omega_2^2\,\mathrm{d}\xi
=\frac{3}{(N+1)(N+3)},
\qquad g=h_2+h_4.
\end{align}
In fact, $h_2\not\equiv0$: at
$\xi_*=(1,1,1,0,\ldots,0)/\sqrt{3}$, we have
\[
h_2(\xi_*)=\frac{2}{N+5}\left(2-\frac{3}{N+1}\right)>0.
\]

By \eqref{FHf} and \eqref{defg2}, we have
\[
\int_{\mathbb{S}^N}
\frac{g(\eta)}{|\xi-\eta|^\alpha}\,\mathrm{d}\eta
=\mu_2(\alpha)h_2(\xi)+\mu_4(\alpha)h_4(\xi).
\]
Using again the orthogonality of spherical harmonics
of different degrees, we obtain
\begin{align*}
\int_{\mathbb{S}^N}\int_{\mathbb{S}^N}
\frac{\omega_2^2(\xi)\omega_2^2(\eta)}
{|\xi-\eta|^\alpha}\,\mathrm{d}\xi\mathrm{d}\eta
-\frac{\mu_0(\alpha)}{|\mathbb{S}^N|}
\left(
\int_{\mathbb{S}^N}\omega_2^2\,\mathrm{d}\xi
\right)^2
&=\int_{\mathbb{S}^N}\int_{\mathbb{S}^N}
\frac{g(\xi)g(\eta)}{|\xi-\eta|^\alpha}
\,\mathrm{d}\xi\mathrm{d}\eta\\
&=\int_{\mathbb{S}^N}
(h_2+h_4)
\big(\mu_2(\alpha)h_2+\mu_4(\alpha)h_4\big)
\,\mathrm{d}\xi\\
&=\mu_2(\alpha)\int_{\mathbb{S}^N}
h_2^2\,\mathrm{d}\xi
+\mu_4(\alpha)\int_{\mathbb{S}^N}
h_4^2\,\mathrm{d}\xi\\
&>0,
\end{align*}
where the strict inequality follows from
$\mu_2(\alpha)>0$, $\mu_4(\alpha)>0$, and
$h_2\not\equiv 0$.
    Since $1<2_{\alpha}^{\ast}<2$, it follows from \eqref{eq:case3-fourth} that the coefficient of $\epsilon^2$ in the expansion of $\mathfrak{L}(f_\epsilon)$ is strictly negative. Thus, in this case, for $\epsilon>0$ sufficiently small, the desired strict inequality \eqref{stisb} also holds.

    To sum up, the three cases exhaust the admissible parameter range and complete the proof of Theorem \ref{thmcnsub}.
\end{proof}
\section{Existence of minimizers}\label{sectem}
    In this section, we establish attainment of $c_{\mathrm{NS}}$. We first derive the strict two-peak bound and then prove compactness of normalized minimizing sequences.
    Following the arguments as in \cite{Ko25}, we start by introducing some notations. Denote the $\|\cdot \|_\star$-{\em normalized} Talenti type bubble by
    \begin{align}\label{defnbx}
    B(x)=C_{N,s,\alpha}\left(1+|x|^{2}\right)
    ^{-\frac{N-2s}{2}},
    \end{align}
    with $C_{N,s,\alpha}>0$ chosen such that $\|B\|_{\star}=1$, where
    \begin{align}\label{defnn}
    \|B\|_{\star}:=\left(\int_{\mathbb{R}^N}(|x|^{-\alpha} \star |B|^{2_{\alpha}^{\ast}})|B|^{2_{\alpha}^{\ast}} \mathrm{d}x\right)^{\frac{1}{2\cdot 2_{\alpha}^{\ast}}}.
    \end{align}
    Denote also $B_{\lambda,z}(x):=\lambda^{\frac{N-2s}{2}}B(\lambda (x-z))$ for $\lambda>0$ and $z\in\mathbb{R}^N$, which satisfies
    \begin{align}\label{nne1}
    \|B_{\lambda,z}\|_{\star}=1,\
    \|(-\Delta)^{\frac{s}{2}} B_{\lambda,z}\|^2_{2}
    =\mathcal{S}_\alpha,\ (-\Delta)^s B_{\lambda,z}=\mathcal{S}_\alpha(|x|^{-\alpha}\star B_{\lambda,z}^{2_{\alpha}^{\ast}})B_{\lambda,z}^{2_{\alpha}^{\ast}-1},
    \end{align}
    and
    \begin{align}\label{nne2}
    \|B_{\lambda,z}\|_{2^*}^{2^*}
    =\mathcal{C}_{\mathrm{HLS}}^{-\frac{2^*}{2\cdot 2_{\alpha}^{\ast}}},\
    (-\Delta)^s B_{\lambda,z}=\mathcal{S}_\alpha \mathcal{C}_{\mathrm{HLS}}^{\frac{2^*}{2\cdot 2_{\alpha}^{\ast}}}B_{\lambda,z}^{2^*-1}.
    \end{align}
    We denote by
    \[
    \mathcal{M}_1:=\{B_{\lambda,z}: \lambda>0, z\in\mathbb{R}^N\}\subset \mathcal{M}
    \]
    the submanifold of $\mathcal{M}$ consisting of $\|\cdot \|_\star$-{\em normalized} Talenti bubbles.

    It does not seem clear whether the functional $\mathfrak{L}$ defined as in \eqref{defbdte} decreases or increases under rearrangement. Konig in \cite[Lemma 2.2]{Ko25} established next lemma which gives a convenient reformulation of the distant $\mathrm{dist}(u,\mathcal{M})^2$ in terms of a new optimization problem
    \begin{equation}\label{defmu}
    \mathrm{\mathbf{m}}(u):=\sup_{v\in \mathcal{M}_1}(u,v^{2^{\ast}-1})^2.
    \end{equation}
    Here,
    \[
    (u,v^{2^{\ast}-1})
    :=\int_{\mathbb{R}^N}v^{2^*-1}u\mathrm{d}x
    \]
    denotes the pairing between $L^{2^*}(\mathbb{R}^N)$ and its dual $(L^{2^*}(\mathbb{R}^N))'$.
    \begin{lemma}\label{lemma:rd}
    Let $u\in \dot{H}^s(\mathbb{R}^N)\setminus \mathcal{M}$, it holds that
    \begin{align}\label{rd}
    \mathrm{dist}(u,\mathcal{M})^2
    =\|(-\Delta)^{\frac{s}{2}} u\|_{2}^2
    -\mathcal{S}_\alpha \mathcal{C}_{\mathrm{HLS}}^{\frac{2^*}{2_{\alpha}^{\ast}}}
    \mathrm{\mathbf{m}}(u).
    \end{align}
    Moreover, $\mathrm{dist}(u,\mathcal{M})$ can always be achieved, and the function $\mathcal{C}_{\mathrm{HLS}}^{\frac{2^*}{2\cdot 2_{\alpha}^{\ast}}}(u,v^{2^*-1})v$ optimizes $\mathrm{dist}(u,\mathcal{M})$ if and only if $v\in \mathcal{M}_1$ optimizes $\mathrm{\mathbf{m}}(u)$. Furthermore, $\mathrm{\mathbf{m}}(u)>0$ for any non-zero $u\in \dot{H}^s(\mathbb{R}^N)$.
    \end{lemma}
    \begin{proof}
    The proof can be deduced directly from the proof of \cite[Lemma 2.2]{Ko25} multiplying by a suitable constant, so we omit it.
    \end{proof}
    Note that from the definition of $\mathrm{\mathbf{m}}$, we have
    \begin{align}\label{mi}
    \mathrm{\mathbf{m}}(u)\leq \mathcal{C}_{\mathrm{HLS}}^{-\frac{2^*}{2_{\alpha}^{\ast}}}\|u\|_\star^2,\quad \forall u\in \dot{H}^s(\mathbb{R}^N),
    \end{align}
    and equality holds if and only if $u\in \mathcal{M}$.
    In fact, for any $u\in \mathcal{D}^{s,2}_0(\mathbb{R}^N)$ and $v\in \mathcal{M}_1$, from \eqref{nne1} and \eqref{nne2} we have
    \begin{align*}
    \int_{\mathbb{R}^N}v^{2^*-1}u\mathrm{d}x
    =\mathcal{C}_{\mathrm{HLS}}^{-\frac{2^*}{2\cdot 2_{\alpha}^{\ast}}}
    \int_{\mathbb{R}^N}(|x|^{-\alpha}\star v^{2_{\alpha}^{\ast}})v^{2_{\alpha}^{\ast}-1}u\mathrm{d}x,
    \end{align*}
    then the Cauchy-Schwarz inequality and H\"{o}lder inequality indicate
    \begin{align*}
    \left(\int_{\mathbb{R}^N}v^{2^*-1}u\mathrm{d}x\right)^2
    & \leq \mathcal{C}_{\mathrm{HLS}}^{-\frac{2^*}{2_{\alpha}^{\ast}}}
    \int_{\mathbb{R}^N}(|x|^{-\alpha}\star v^{2_{\alpha}^{\ast}})v^{2_{\alpha}^{\ast}}\mathrm{d}x
    \int_{\mathbb{R}^N}(|x|^{-\alpha}\star v^{2_{\alpha}^{\ast}-1}u)v^{2_{\alpha}^{\ast}-1}u\mathrm{d}x
    \\
    & \leq \mathcal{C}_{\mathrm{HLS}}^{-\frac{2^*}{2_{\alpha}^{\ast}}}
    \|v\|_\star^{2(2\cdot 2_{\alpha}^{\ast}-1)}
    \|u\|_\star^{2}= \mathcal{C}_{\mathrm{HLS}}^{-\frac{2^*}{2_{\alpha}^{\ast}}}
    \|u\|_\star^{2},
    \end{align*}
    which implies \eqref{mi} holds. Therefore, from \eqref{rd} and \eqref{mi} we have
    \begin{align}\label{sru}
    \|(-\Delta)^{\frac{s}{2}} u\|^2_{2}
    -\mathcal{S}_{\alpha}\|u\|_\star^2
    \leq 1\cdot\mathrm{dist}(u,\mathcal{M})^2,\quad \forall u\in\dot{H}^s(\mathbb{R}^N),
    \end{align}
    moreover, the constant $1$ is sharp and the inequality is strict for any $u\in \dot{H}^s(\mathbb{R}^N)\setminus \mathcal{M}$, which may be of independent interest.
\subsection{Two-peaks upper bound}\label{tbup}
    Now, we will show that the best stability constant $c_{\mathrm{NS}}$ satisfies
    \[
    c_{\mathrm{NS}}< 2-2^{\frac{1}{2_{\alpha}^{\ast}}}.
    \]
    We will do so by considering a sequence of test functions of the form
    \begin{align}\label{ul}
    u^{\lambda}(x):=B(x)+B_\lambda(x),
    \end{align}
    as $\lambda\to 0^+$, where $B_\lambda(x):=B_{\lambda,\mathbf{0}}(x)$. The following lemma contains the needed expansion of the terms appearing in $\mathfrak{L}(u^\lambda)$, where $\mathfrak{L}$ is defined as in \eqref{defbdte}, that is,
    \begin{align*}
    \mathfrak{L}(u)=\frac{\|(-\Delta)^{\frac{s}{2}} u\|_{2}^2
    -\mathcal{S}_{\alpha}\left(\int_{\mathbb{R}^N}(|x|^{-\alpha} \star |u|^{2_{\alpha}^{\ast}})|u|^{2_{\alpha}^{\ast}} \mathrm{d}x\right)^{\frac{1}{2_{\alpha}^{\ast}}}}
    {\mathrm{dist}(u,\mathcal{M})^2},\quad \mbox{for}\ u\in \dot{H}^s(\mathbb{R}^N)
    \setminus \mathcal{M}.
    \end{align*}
    \begin{lemma}\label{lemma:ulc}
    Let $N\geq 1$, $0<s<\frac{N}{2}$ and $0<\alpha<N$. As $\lambda\to 0^+$, the following holds:
    \begin{itemize}
    \item[$(i)$]
    $\|(-\Delta)^{\frac{s}{2}} u^\lambda\|_{2}^2
    =2\mathcal{S}_\alpha
    +2\mathcal{S}_\alpha c_0 \mathcal{C}_{\mathrm{HLS}}^{\frac{2^*}{2\cdot 2_{\alpha}^{\ast}}} \lambda^{\frac{N-2s}{2}}
    +o\left(\lambda^{\frac{N-2s}{2}}\right);$
    \item[$(ii)$]
    $\mathrm{dist}(u_\lambda,\mathcal{M})^2
    =\mathcal{S}_\alpha
    +o\left(\lambda^{\frac{N-2s}{2}}\right);$
    \item[$(iii)$]
    $\left(\int_{\mathbb{R}^N}(|x|^{-\alpha} \star |u^\lambda|^{2_{\alpha}^{\ast}})|u^\lambda|^{2_{\alpha}^{\ast}} \mathrm{d}x\right)^{\frac{1}{2_{\alpha}^{\ast}}}
    =2^{\frac{1}{2_{\alpha}^{\ast}}}
    +2^{\frac{1}{2_{\alpha}^{\ast}}+1}c_0
    \mathcal{C}_{\mathrm{HLS}}^{\frac{2^*}{2\cdot 2_{\alpha}^{\ast}}}
    \lambda^{\frac{N-2s}{2}}
    +o\left(\lambda^{\frac{N-2s}{2}}\right),$
    \end{itemize}
    where $c_0=B(0)\int_{\mathbb{R}^N}B^{2^*-1}\mathrm{d}x$.
    \end{lemma}
    \begin{proof}
    Note that $(i)$ and $(ii)$ have been proved in \cite[Proposition 3.1]{Ko25} multiplying by a suitable constant, we only need to prove $(iii)$. It is obvious that the convolution $(|x|^{-\alpha}\star |u^\lambda|^{2_{\alpha}^{\ast}})$ is radially symmetric, then we can rewrite
    \begin{align*}
    & \int_{\mathbb{R}^N}(|x|^{-\alpha} \star |u^\lambda|^{2_{\alpha}^{\ast}})|u^\lambda|^{2_{\alpha}^{\ast}} \mathrm{d}x
    \\
    & =\left|\mathbb{S}^{N-1}\right|^2\int_0^\infty\int_0^\infty
    \frac{(B_\lambda(r)+B(r))^{2_{\alpha}^{\ast}}
    (B_\lambda(t)+B(t))^{2_{\alpha}^{\ast}}}
    {|t-r|^\alpha}r^{N-1}t^{N-1}\mathrm{d}r\mathrm{d}t.
    \end{align*}
    Using that inversion $r\mapsto \frac{1}{\lambda r}, t\mapsto \frac{1}{\lambda t}$ we have
    \begin{align*}
    & \int_0^{\lambda^{-1/2}}\int_0^\infty
    \frac{(B_\lambda(r)+B(r))^{2_{\alpha}^{\ast}}
    (B_\lambda(t)+B(t))^{2_{\alpha}^{\ast}}}
    {|t-r|^\alpha}r^{N-1}t^{N-1}\mathrm{d}r\mathrm{d}t
    \\
    & = \int_{\lambda^{-1/2}}^\infty\int_0^\infty
    \frac{(B_\lambda(r)+B(r))^{2_{\alpha}^{\ast}}
    (B_\lambda(t)+B(t))^{2_{\alpha}^{\ast}}}
    {|t-r|^\alpha}r^{N-1}t^{N-1}\mathrm{d}r\mathrm{d}t,
    \end{align*}
    therefore,
    \begin{footnotesize}\begin{align*}
    \int_{\mathbb{R}^N}(|x|^{-\alpha} \star |u^\lambda|^{2_{\alpha}^{\ast}})|u^\lambda|^{2_{\alpha}^{\ast}} \mathrm{d}x
    & = 2\int_{\mathrm{B}(\mathbf{0},\lambda^{-1/2})}
    \int_{\mathbb{R}^N}
    \frac{(B_\lambda(y)+B(y))^{2_{\alpha}^{\ast}}
    (B_\lambda(x)+B(x))^{2_{\alpha}^{\ast}}}
    {|x-y|^\alpha}
    \mathrm{d}y\mathrm{d}x
    \\
    & = 2\int_{\mathrm{B}(\mathbf{0},\lambda^{-1/2})}
    \int_{\mathrm{B}(\mathbf{0},\lambda^{-1/2})}
    \frac{(B_\lambda(y)+B(y))^{2_{\alpha}^{\ast}}
    (B_\lambda(x)+B(x))^{2_{\alpha}^{\ast}}}
    {|x-y|^\alpha}
    \mathrm{d}y\mathrm{d}x
    \\
    & \quad +2\int_{\mathrm{B}(\mathbf{0},\lambda^{-1/2})}
    \int_{\mathbb{R}^N\setminus \mathrm{B}(\mathbf{0},\lambda^{-1/2})}
    \frac{(B_\lambda(y)+B(y))^{2_{\alpha}^{\ast}}
    (B_\lambda(x)+B(x))^{2_{\alpha}^{\ast}}}
    {|x-y|^\alpha}
    \mathrm{d}y\mathrm{d}x,
    \end{align*}\end{footnotesize}\noindent
    where $\mathrm{B}(\mathbf{0},\lambda^{-1/2})$ denotes the ball with radius $\lambda^{-1/2}$ cantered at the origin.
    Note that in $\mathrm{B}(\mathbf{0},\lambda^{-1/2})$ we have $0<B_{\lambda}\leq B$, while in $\mathbb{R}^N\setminus \mathrm{B}(\mathbf{0},\lambda^{-1/2})$ we have $0<B\leq B_{\lambda}$.
    Thus,
    \begin{align*}
    & \int_{\mathrm{B}(\mathbf{0},\lambda^{-1/2})}
    \int_{\mathbb{R}^N\setminus \mathrm{B}(\mathbf{0},\lambda^{-1/2})}
    \frac{(B_\lambda(y)+B(y))^{2_{\alpha}^{\ast}}
    (B_\lambda(x)+B(x))^{2_{\alpha}^{\ast}}}
    {|x-y|^\alpha}
    \mathrm{d}y\mathrm{d}x
    \\
    & \leq 2^{2\cdot 2_{\alpha}^{\ast}}
    \int_{\mathrm{B}(\mathbf{0},\lambda^{-1/2})}
    \int_{\mathbb{R}^N\setminus \mathrm{B}(\mathbf{0},\lambda^{-1/2})}
    \frac{B_\lambda(y)^{2_{\alpha}^{\ast}}
    B(x)^{2_{\alpha}^{\ast}}}
    {|x-y|^\alpha}
    \mathrm{d}y\mathrm{d}x
    \\
    & \leq 2^{2\cdot 2_{\alpha}^{\ast}}
    \int_{\mathrm{B}(\mathbf{0},\lambda^{-1/2})}
    \int_{\mathbb{R}^N}
    \frac{B_\lambda(y)^{2_{\alpha}^{\ast}}
    B(x)^{2_{\alpha}^{\ast}}}
    {|x-y|^\alpha}
    \mathrm{d}y\mathrm{d}x
    \\
    & = 2^{2\cdot 2_{\alpha}^{\ast}}\mathcal{C}_{\mathrm{HLS}}^{\frac{2^*}{2\cdot 2_{\alpha}^{\ast}}}
    \int_{\mathrm{B}(\mathbf{0},\lambda^{-1/2})}
    B_\lambda(y)^{2^*-2_{\alpha}^{\ast}}B(x)^{2_{\alpha}^{\ast}}
    \mathrm{d}x
    \\
    & =O\left(\lambda^{\frac{N}{2}}\right)
    =o\left(\lambda^{\frac{N-2s}{2}}\right).
    \end{align*}
    Furthermore, since $(1+t)^{2_{\alpha}^{\ast}}=1+2_{\alpha}^{\ast} t+O(t^2)$ uniformly for $t\in (0,1]$, we have
    \begin{align}\label{TEF}
    (B+B_\lambda)^{2_{\alpha}^{\ast}}
    =B^{2_{\alpha}^{\ast}}
    \left(1+\frac{B_\lambda}{B}\right)^{2_{\alpha}^{\ast}}
    =B^{2_{\alpha}^{\ast}}+2_{\alpha}^{\ast} B^{2_{\alpha}^{\ast}-1}B_\lambda
    +O\left(B^{2_{\alpha}^{\ast}-2}B_\lambda^2\right)
    \end{align}
    uniformly in $\mathrm{B}(\mathbf{0},\lambda^{-1/2})$. Therefore,
    \begin{align*}
    & \int_{\mathrm{B}(\mathbf{0},\lambda^{-1/2})}
    \int_{\mathrm{B}(\mathbf{0},\lambda^{-1/2})}
    \frac{(B_\lambda(y)+B(y))^{2_{\alpha}^{\ast}}
    (B_\lambda(x)+B(x))^{2_{\alpha}^{\ast}}}
    {|x-y|^\alpha}
    \mathrm{d}y\mathrm{d}x
    \\
    & = \int_{\mathrm{B}(\mathbf{0},\lambda^{-1/2})}
    \int_{\mathrm{B}(\mathbf{0},\lambda^{-1/2})}
    \frac{B(y)^{2_{\alpha}^{\ast}}
    B(x)^{2_{\alpha}^{\ast}}}
    {|x-y|^\alpha}
    \mathrm{d}y\mathrm{d}x
    \\
    & \quad + 2\cdot 2_{\alpha}^{\ast}\int_{\mathrm{B}(\mathbf{0},\lambda^{-1/2})}
    \int_{\mathrm{B}(\mathbf{0},\lambda^{-1/2})}
    \frac{B(y)^{2_{\alpha}^{\ast}}
    B(x)^{2_{\alpha}^{\ast}-1}B_\lambda(x)}
    {|x-y|^\alpha}
    \mathrm{d}y\mathrm{d}x
    \\
    & \quad + (2_{\alpha}^{\ast})^2\int_{\mathrm{B}(\mathbf{0},\lambda^{-1/2})}
    \int_{\mathrm{B}(\mathbf{0},\lambda^{-1/2})}
    \frac{B(y)^{2_{\alpha}^{\ast}-1}B_\lambda(y)
    B(x)^{2_{\alpha}^{\ast}-1}B_\lambda(x)}
    {|x-y|^\alpha}
    \mathrm{d}y\mathrm{d}x
    \\
    & \quad + O\left(\int_{\mathrm{B}(\mathbf{0},\lambda^{-1/2})}
    \int_{\mathrm{B}(\mathbf{0},\lambda^{-1/2})}
    \frac{B(y)^{2_{\alpha}^{\ast}}
    B(x)^{2_{\alpha}^{\ast}-2}B_\lambda(x)^2}
    {|x-y|^\alpha}
    \mathrm{d}y\mathrm{d}x\right)
    \\
    & \quad + O\left(\int_{\mathrm{B}(\mathbf{0},\lambda^{-1/2})}
    \int_{\mathrm{B}(\mathbf{0},\lambda^{-1/2})}
    \frac{B(y)^{2_{\alpha}^{\ast}-1}B_\lambda(y)
    B(x)^{2_{\alpha}^{\ast}-2}B_\lambda(x)^2}
    {|x-y|^\alpha}
    \mathrm{d}y\mathrm{d}x\right)
    \\
    & \quad + O\left(\int_{\mathrm{B}(\mathbf{0},\lambda^{-1/2})}
    \int_{\mathrm{B}(\mathbf{0},\lambda^{-1/2})}
    \frac{B(y)^{2_{\alpha}^{\ast}-2}B_\lambda(y)^2
    B(x)^{2_{\alpha}^{\ast}-2}B_\lambda(x)^2}
    {|x-y|^\alpha}
    \mathrm{d}y\mathrm{d}x\right).
    \end{align*}
    Now, straightforward calculations show
    \begin{footnotesize}\begin{align*}
    \int_{\mathrm{B}(\mathbf{0},\lambda^{-1/2})}
    \int_{\mathrm{B}(\mathbf{0},\lambda^{-1/2})}
    \frac{B(y)^{2_{\alpha}^{\ast}}
    B(x)^{2_{\alpha}^{\ast}}}
    {|x-y|^\alpha}
    \mathrm{d}y\mathrm{d}x
    & =\int_{\mathbb{R}^N}
    \int_{\mathbb{R}^N}
    \frac{B(y)^{2_{\alpha}^{\ast}}
    B(x)^{2_{\alpha}^{\ast}}}
    {|x-y|^\alpha}
    \mathrm{d}y\mathrm{d}x
    \\
    &\quad - 2\int_{\mathrm{B}(\mathbf{0},\lambda^{-1/2})}
    \int_{\mathbb{R}^N\setminus \mathrm{B}(\mathbf{0},\lambda^{-1/2})}
    \frac{B(y)^{2_{\alpha}^{\ast}}
    B(x)^{2_{\alpha}^{\ast}}}
    {|x-y|^\alpha}
    \mathrm{d}y\mathrm{d}x
    \\
    &\quad - \int_{\mathbb{R}^N\setminus \mathrm{B}(\mathbf{0},\lambda^{-1/2})}
    \int_{\mathbb{R}^N\setminus \mathrm{B}(\mathbf{0},\lambda^{-1/2})}
    \frac{B(y)^{2_{\alpha}^{\ast}}
    B(x)^{2_{\alpha}^{\ast}}}
    {|x-y|^\alpha}
    \mathrm{d}y\mathrm{d}x
    \\
    & = 1+o\left(\lambda^{\frac{N-2s}{2}}\right),
    \end{align*}\end{footnotesize}\noindent
    and
    \begin{align*}
    & \int_{\mathrm{B}(\mathbf{0},\lambda^{-1/2})}
    \int_{\mathrm{B}(\mathbf{0},\lambda^{-1/2})}
    \frac{B(y)^{2_{\alpha}^{\ast}}
    B(x)^{2_{\alpha}^{\ast}-1}B_\lambda(x)}
    {|x-y|^\alpha}
    \mathrm{d}y\mathrm{d}x
    \\
    & =
    \int_{\mathrm{B}(\mathbf{0},\lambda^{-1/2})}
    \int_{\mathbb{R}^N}
    \frac{B(y)^{2_{\alpha}^{\ast}}
    B(x)^{2_{\alpha}^{\ast}-1}B_\lambda(x)}
    {|x-y|^\alpha}
    \mathrm{d}y\mathrm{d}x
    \\
    &\quad - \int_{\mathrm{B}(\mathbf{0},\lambda^{-1/2})}
    \int_{\mathbb{R}^N\setminus \mathrm{B}(\mathbf{0},\lambda^{-1/2})}
    \frac{B(y)^{2_{\alpha}^{\ast}}
    B(x)^{2_{\alpha}^{\ast}-1}B_\lambda(x)}
    {|x-y|^\alpha}
    \mathrm{d}y\mathrm{d}x
    \\
    & =
    \mathcal{C}_{\mathrm{HLS}}^{\frac{2^*}{2\cdot 2_{\alpha}^{\ast}}}\int_{\mathrm{B}(\mathbf{0},\lambda^{-1/2})}
    B^{2^*-1}B_\lambda\mathrm{d}x
    \\
    &\quad - \int_{\mathrm{B}(\mathbf{0},\lambda^{-1/2})}
    \int_{\mathbb{R}^N\setminus \mathrm{B}(\mathbf{0},\lambda^{-1/2})}
    \frac{B(y)^{2_{\alpha}^{\ast}}
    B(x)^{2_{\alpha}^{\ast}-1}B_\lambda(x)}
    {|x-y|^\alpha}
    \mathrm{d}y\mathrm{d}x
    \\
    & = \mathcal{C}_{\mathrm{HLS}}^{\frac{2^*}{2\cdot 2_{\alpha}^{\ast}}}c_0\lambda^{\frac{N-2s}{2}}
    +o\left(\lambda^{\frac{N-2s}{2}}\right).
    \end{align*}
    Moreover, when $\alpha\leq 4s$, by HLS inequality we have
    \begin{align}\label{b*b*1}
    & \int_{\mathrm{B}(\mathbf{0},\lambda^{-1/2})}
    \int_{\mathrm{B}(\mathbf{0},\lambda^{-1/2})}
    \frac{B(y)^{2_{\alpha}^{\ast}-1}B_\lambda(y)
    B(x)^{2_{\alpha}^{\ast}-1}B_\lambda(x)}
    {|x-y|^\alpha}
    \mathrm{d}y\mathrm{d}x
    \nonumber\\
    & \leq \int_{\mathbb{R}^N}
    \int_{\mathbb{R}^N}
    \frac{B(y)^{2_{\alpha}^{\ast}-1}B_\lambda(y)
    B(x)^{2_{\alpha}^{\ast}-1}B_\lambda(x)}
    {|x-y|^\alpha}
    \mathrm{d}y\mathrm{d}x
    \nonumber\\
    & \leq \mathcal{C}_{\mathrm{HLS}}
    \left(\int_{\mathbb{R}^N}
    \left|B^{2_{\alpha}^{\ast}-1}B_\lambda\right|^{\frac{2N}{2N-\alpha}}
    \mathrm{d}x\right)^{\frac{2N-\alpha}{N}}
    \nonumber\\
    & = \mathcal{C}_{\mathrm{HLS}}
    \left(\int_{\mathrm{B}(\mathbf{0},\lambda^{-1})}
    \left|B^{2_{\alpha}^{\ast}-1}B_\lambda\right|^{\frac{2N}{2N-\alpha}}
    \mathrm{d}x
    +\int_{\mathbb{R}^N\setminus\mathrm{B}(\mathbf{0},\lambda^{-1})}
    \left|B^{2_{\alpha}^{\ast}-1}B_\lambda\right|^{\frac{2N}{2N-\alpha}}
    \mathrm{d}x\right)^{\frac{2N-\alpha}{N}}.
    \end{align}
    It is not difficult to verify that
    \begin{align*}
    \int_{\mathrm{B}(\mathbf{0},\lambda^{-1})}
    \left|B^{2_{\alpha}^{\ast}-1}B_\lambda\right|^{\frac{2N}{2N-\alpha}}
    \mathrm{d}x
    =\left\{ \arraycolsep=1.5pt
       \begin{array}{ll}
        O\left(\lambda^{\frac{N(N-2s)}{2N-\alpha}}\right)\ \ &\mbox{if}\ \alpha<4s,\\[3mm]
        O\left(\lambda^{\frac{N}{2}}\left|\ln \lambda\right|\right)\ \ &\mbox{if}\ \alpha=4s,
        \end{array}
    \right.
    \end{align*}
    and
    \begin{align*}
    \int_{\mathbb{R}^N\setminus\mathrm{B}(\mathbf{0},\lambda^{-1})}
    \left|B^{2_{\alpha}^{\ast}-1}B_\lambda\right|^{\frac{2N}{2N-\alpha}}
    \mathrm{d}x
    =O\left(\lambda^{\frac{N(N+2s-\alpha)}{2N-\alpha}}\right)
    =O\left(\lambda^{\frac{N(N-2s)}{2N-\alpha}}\right).
    \end{align*}
    When $\alpha>4s$, let us define a smooth nonnegative function $\rho_{\lambda}$ which satisfies
    $\rho_{\lambda}(x)\leq 1$ in $\mathbb{R}^N$, $\rho_{\lambda}(x)=1$ in $\mathrm{B}(\mathbf{0},\lambda^{-1/2})$ and $\rho_{\lambda}(x)=0$ in $\mathbb{R}^N\setminus\mathrm{B}(\mathbf{0},\lambda^{-\kappa_\alpha})$, where $\kappa_\alpha\in (\frac{1}{2}, \frac{N-2s}{2(\alpha-4s)})$.
    Meanwhile, we notice that $B_\lambda(x)\leq C\lambda^{\frac{N-2s}{2}}$ for some constant $C>0$ in ${\mathrm{B}(\mathbf{0},\lambda^{-1/2})}$, thus when $\alpha>4s$, by HLS inequality we also have
    \begin{align}\label{b*b*2}
    & \int_{\mathrm{B}(\mathbf{0},\lambda^{-1/2})}
    \int_{\mathrm{B}(\mathbf{0},\lambda^{-1/2})}
    \frac{B(y)^{2_{\alpha}^{\ast}-1}B_\lambda(y)
    B(x)^{2_{\alpha}^{\ast}-1}B_\lambda(x)}
    {|x-y|^\alpha}
    \mathrm{d}y\mathrm{d}x
    \nonumber\\
    & \leq C^2\lambda^{N-2s}\int_{\mathrm{B}(\mathbf{0},\lambda^{-1/2})}
    \int_{\mathrm{B}(\mathbf{0},\lambda^{-1/2})}
    \frac{B(y)^{2_{\alpha}^{\ast}-1}
    B(x)^{2_{\alpha}^{\ast}-1}}
    {|x-y|^\alpha}
    \mathrm{d}y\mathrm{d}x
    \nonumber\\
    & \leq C^2\lambda^{N-2s}\int_{\mathbb{R}^N}
    \int_{\mathbb{R}^N}
    \frac{B(y)^{2_{\alpha}^{\ast}-1}\rho_\lambda(y)
    B(x)^{2_{\alpha}^{\ast}-1}\rho_\lambda(x)}
    {|x-y|^\alpha}
    \mathrm{d}y\mathrm{d}x
    \nonumber\\
    & \leq C^2\mathcal{C}_{\mathrm{HLS}}\lambda^{N-2s}
    \left(\int_{\mathbb{R}^N}
    B^{\frac{2N(2_{\alpha}^{\ast}-1)}{2N-\alpha}}
    \rho_\lambda^{\frac{2N}{2N-\alpha}}
    \mathrm{d}x\right)^{\frac{2N-\alpha}{N}}
    \nonumber\\
    & \leq C^2\mathcal{C}_{\mathrm{HLS}}\lambda^{N-2s}
    \left(\int_{\mathrm{B}(\mathbf{0},\lambda^{-\kappa_\alpha})}
    B^{\frac{2N(2_{\alpha}^{\ast}-1)}{2N-\alpha}}
    \mathrm{d}x\right)^{\frac{2N-\alpha}{N}}
    \nonumber\\
    &
    =O\left(\lambda^{N-2s- (\alpha-4s)\kappa_{\alpha}}\right).
    \end{align}
    Combining with \eqref{b*b*1} and \eqref{b*b*2} we have
    \begin{align*}
    &\int_{\mathrm{B}(\mathbf{0},\lambda^{-1/2})}
    \int_{\mathrm{B}(\mathbf{0},\lambda^{-1/2})}
    \frac{B(y)^{2_{\alpha}^{\ast}-1}B_\lambda(y)
    B(x)^{2_{\alpha}^{\ast}-1}B_\lambda(x)}
    {|x-y|^\alpha}
    \mathrm{d}y\mathrm{d}x
    \\
    & =\left\{ \arraycolsep=1.5pt
       \begin{array}{ll}
        O\left(\lambda^{N-2s}\right)\ \ &\mbox{if}\ \alpha<4s,\\[3mm]
        O\left(\lambda^{N-2s}\left|\ln \lambda\right|^{\frac{2N-4s}{N}}\right)\ \ &\mbox{if}\ \alpha=4s,\\[3mm]
        O\left(\lambda^{N-2s- (\alpha-4s)\kappa_{\alpha}}\right)\ \ &\mbox{if}\ \alpha>4s,
        \end{array}
    \right.
    \\
    & =o\left(\lambda^{\frac{N-2s}{2}}\right).
    \end{align*}
    Furthermore,
    \begin{align*}
    & \int_{\mathrm{B}(\mathbf{0},\lambda^{-1/2})}
    \int_{\mathrm{B}(\mathbf{0},\lambda^{-1/2})}
    \frac{B(y)^{2_{\alpha}^{\ast}}
    B(x)^{2_{\alpha}^{\ast}-2}B_\lambda(x)^2}
    {|x-y|^\alpha}
    \mathrm{d}y\mathrm{d}x
    \\
    & \leq
    \int_{\mathrm{B}(\mathbf{0},\lambda^{-1/2})}
    \int_{\mathbb{R}^N}
    \frac{B(y)^{2_{\alpha}^{\ast}}
    B(x)^{2_{\alpha}^{\ast}-2}B_\lambda(x)^2}
    {|x-y|^\alpha}
    \mathrm{d}y\mathrm{d}x
    \\
    & =
    \mathcal{C}_{\mathrm{HLS}}^{\frac{2^*}{2\cdot 2_{\alpha}^{\ast}}}\int_{\mathrm{B}(\mathbf{0},\lambda^{-1/2})}
    B^{2^*-2}B_\lambda^2\mathrm{d}x
    = o\left(\lambda^{\frac{N-2s}{2}}\right),
    \end{align*}
    and
    \begin{align*}
    \int_{\mathrm{B}(\mathbf{0},\lambda^{-1/2})}
    \int_{\mathrm{B}(\mathbf{0},\lambda^{-1/2})}
    \frac{B(y)^{2_{\alpha}^{\ast}-1}B_\lambda(y)
    B(x)^{2_{\alpha}^{\ast}-2}B_\lambda(x)^2}
    {|x-y|^\alpha}
    \mathrm{d}y\mathrm{d}x
    & = o\left(\lambda^{\frac{N-2s}{2}}\right),
    \\
    \int_{\mathrm{B}(\mathbf{0},\lambda^{-1/2})}
    \int_{\mathrm{B}(\mathbf{0},\lambda^{-1/2})}
    \frac{B(y)^{2_{\alpha}^{\ast}-2}B_\lambda(y)^2
    B(x)^{2_{\alpha}^{\ast}-2}B_\lambda(x)^2}
    {|x-y|^\alpha}
    \mathrm{d}y\mathrm{d}x
    & =o\left(\lambda^{\frac{N-2s}{2}}\right).
    \end{align*}
    Therefore, in summary
    {\footnotesize\begin{align*}
    \int_{\mathbb{R}^N}(|x|^{-\alpha} \star |u^\lambda|^{2_{\alpha}^{\ast}})|u^\lambda|^{2_{\alpha}^{\ast}} \mathrm{d}x
    & = 2\int_{\mathrm{B}(\mathbf{0},\lambda^{-1/2})}
    \int_{\mathbb{R}^N}
    \frac{(B_\lambda(y)+B(y))^{2_{\alpha}^{\ast}}
    (B_\lambda(x)+B(x))^{2_{\alpha}^{\ast}}}
    {|x-y|^\alpha}
    \mathrm{d}y\mathrm{d}x
    \\
    & =2\left(1+2\cdot 2_{\alpha}^{\ast} c_0 \mathcal{C}_{\mathrm{HLS}}^{\frac{2^*}{2\cdot 2_{\alpha}^{\ast}}}
    \lambda^{\frac{N-2s}{2}}
    +o\left(\lambda^{\frac{N-2s}{2}}\right)\right).
    \end{align*}}\noindent
    Now $(iii)$ follows from the first-order Taylor expansion of $t\mapsto t^{\frac{1}{2_{\alpha}^{\ast}}}$ at $t=1$.
    \end{proof}
    Now, we are ready to prove the two-peaks upper bound for $c_{\mathrm{NS}}$.
\begin{proof}
[\rm\textbf{Proof of Theorem \ref{thmcnsub2}}]
By Lemma \ref{lemma:ulc}, as $\lambda\to 0^+$, we have
    \begin{align*}
    \mathfrak{L}(u^\lambda)
    & =
    \frac{2\mathcal{S}_\alpha+2\mathcal{S}_\alpha c_0 \mathcal{C}_{\mathrm{HLS}}^{\frac{2^*}{2\cdot 2_{\alpha}^{\ast}}}
    \lambda^{\frac{N-2s}{2}}
    -\mathcal{S}_\alpha\left(2^{\frac{1}{2_{\alpha}^{\ast}}}
    +2^{\frac{1}{2_{\alpha}^{\ast}}+1}c_0
    \mathcal{C}_{\mathrm{HLS}}^{\frac{2^*}{2\cdot 2_{\alpha}^{\ast}}}
    \lambda^{\frac{N-2s}{2}}
    \right)+o\left(\lambda^{\frac{N-2s}{2}}\right)}
    {\mathcal{S}_\alpha
    +o\left(\lambda^{\frac{N-2s}{2}}\right)}
    \\
    & = \frac{(2-2^{\frac{1}{2_{\alpha}^{\ast}}})\mathcal{S}_\alpha
    +2\mathcal{S}_\alpha c_0 \mathcal{C}_{\mathrm{HLS}}^{\frac{2^*}{2\cdot 2_{\alpha}^{\ast}}}(1-2^{\frac{1}{2_{\alpha}^{\ast}}})
    \lambda^{\frac{N-2s}{2}}}
    {\mathcal{S}_\alpha}+o\left(\lambda^{\frac{N-2s}{2}}\right)
    \\
    & = (2-2^{\frac{1}{2_{\alpha}^{\ast}}})
    -2(2^{\frac{1}{2_{\alpha}^{\ast}}}-1)c_0
    \mathcal{C}_{\mathrm{HLS}}^{\frac{2^*}{2\cdot 2_{\alpha}^{\ast}}}\lambda^{\frac{N-2s}{2}}
    +o\left(\lambda^{\frac{N-2s}{2}}\right)
    <2-2^{\frac{1}{2_{\alpha}^{\ast}}}.
    \end{align*}
    Moreover, from Lemma \ref{lemma:ulc}-$(ii)$ we know $u^\lambda\in \dot{H}^s(\mathbb{R}^N)
    \setminus \mathcal{M}$ for $\lambda>0$ small enough, therefore $c_{\mathrm{NS}}\leq \mathfrak{L}(u^\lambda)<2-2^{\frac{1}{2_{\alpha}^{\ast}}}$. The proof of Theorem \ref{thmcnsub2} is thereby completed.
\end{proof}
\subsection{Minimizers for the stability constant}\label{mcns}
    Now, following the arguments as in \cite{Ko25}, we are going to show the existence of minimizers for the best stability constant $c_{\mathrm{NS}}$. Let $\{u_n\}\subset \dot{H}^s(\mathbb{R}^N)
    \setminus \mathcal{M}$ be a $\|\cdot \|_\star$-{\em normalized} minimizing sequence for $c_{\mathrm{NS}}$, i.e,
    \begin{align}\label{defms}
    \mathfrak{L}(u_n)=c_{\mathrm{NS}}+o_n(1),\quad \|u_n\|_{\star}=1.
    \end{align}
    Here $o_n(1)$ denotes that $o_n(1)\to 0$ as $n\to \infty$. Then by Lemma \ref{lemma:rd},
    \begin{align*}
    \|(-\Delta)^{\frac{s}{2}} u_n\|^2_{2}
    & =(c_{\mathrm{NS}}+o_n(1))
    \mathrm{dist}(u_n,\mathcal{M})^2
    +\mathcal{S}_{\alpha}\left(\int_{\mathbb{R}^N}(|x|^{-\alpha} \star |u_n|^{2_{\alpha}^{\ast}})|u_n|^{2_{\alpha}^{\ast}} \mathrm{d}x\right)^{\frac{1}{2_{\alpha}^{\ast}}}
    \\
    & \leq (c_{\mathrm{NS}}+o_n(1))
    \|(-\Delta)^{\frac{s}{2}} u_n\|^2_{2}
    +\mathcal{S}_\alpha.
    \end{align*}
    Since $c_{\mathrm{NS}}<2-2^{\frac{1}{2_{\alpha}^{\ast}}}<1$ by \eqref{cnsubt}, which implies that $\{u_n\}$ is bounded in $\dot{H}^s(\mathbb{R}^N)$. By a theorem of Lions \cite{Li85-2}, up to translations and scalings, we may assume that $u_n\rightharpoonup u_0\not\equiv 0$ weakly in $\dot{H}^s(\mathbb{R}^N)$. Let $v_n:=u_n-u_0$, we can thus rewrite
    \begin{align}\label{defvnwc}
    u_n=v_n+u_0 \quad \mbox{for some}\ u_0\in\dot{H}^s(\mathbb{R}^N)\setminus\{0\},\quad v_n\rightharpoonup 0\quad \mbox{weakly in}\ \dot{H}^s(\mathbb{R}^N).
    \end{align}

    We first check that if the convergence is strong, then a minimizer of $c_{\mathrm{NS}}$ must exist. Recall the following Br\'{e}zis-Lieb type lemma  with nonlocal term (see \cite[Lemma 2.2]{DGY22})
    \begin{align}\label{bllnl}
    1=\|u_n\|_\star^{2\cdot 2_{\alpha}^{\ast}}
    =\|v_n\|_\star^{2\cdot 2_{\alpha}^{\ast}}+\|u_0\|_\star^{2\cdot 2_{\alpha}^{\ast}}+o_n(1).
    \end{align}
    \begin{proposition}\label{prop:sc}
    Assume $N\geq 2$, $0<s<\frac{N}{2}$ and $0<\alpha<N$. Let $\{u_n\}\subset \dot{H}^s(\mathbb{R}^N)
    \setminus \mathcal{M}$ satisfy \eqref{defms} and \eqref{defvnwc}, and suppose that $v_n\to 0$ strongly in $\dot{H}^s(\mathbb{R}^N)$. Then $u_0$ is a minimizer of $c_{\mathrm{NS}}$.
    \end{proposition}
    \begin{proof}
    If $v_n\to 0$ strongly in $\dot{H}^s(\mathbb{R}^N)$, then $\|(-\Delta)^{\frac{s}{2}} u_n\|^2_{2}\to \|(-\Delta)^{\frac{s}{2}} u_0\|^2_{2}$ and $\mathrm{dist}(u_n,\mathcal{M})\to \mathrm{dist}(u_0,\mathcal{M})$.  The fractional nonlocal Sobolev inequality \eqref{NSI} indicates that
    $$\|v_n\|_\star^{2}\leq \mathcal{S}_\alpha^{-1}\|(-\Delta)^{\frac{s}{2}} v_n\|^2_{2}\to 0,
    $$
    then from \eqref{bllnl}, it holds also that
    \begin{align*}
    \int_{\mathbb{R}^N}(|x|^{-\alpha} \star |u_n|^{2_{\alpha}^{\ast}})|u_n|^{2_{\alpha}^{\ast}} \mathrm{d}x
    \to \int_{\mathbb{R}^N}(|x|^{-\alpha} \star |u_0|^{2_{\alpha}^{\ast}})|u_0|^{2_{\alpha}^{\ast}} \mathrm{d}x.
    \end{align*}
    Consequently, if $\mathrm{dist}(u_0,\mathcal M)>0$, then $\mathfrak L(u_n)\to\mathfrak L(u_0)=c_{\mathrm{NS}}$. It remains to exclude $u_0\in\mathcal M$.
    But for sequence $\{u_n\}$ such that $\mathrm{dist}(u_n,\mathcal{M})\to 0$ satisfying
    \begin{align*}
    \|(-\Delta)^{\frac{s}{2}} u_n\|_{2}\geq \mathcal{S}_\alpha^{1/2}\|u_n\|_\star=\mathcal{S}_\alpha^{1/2},
    \end{align*}
    it is known from Lemma \ref{lemma:rtnm2b} that $\liminf_{n\to\infty}\mathfrak{L}(u_n)\geq c_{\mathrm{NS}}^{\mathrm{spec}}$,
    which leads to a conflict with \eqref{cnsubs} that $c_{\mathrm{NS}}<c_{\mathrm{NS}}^{\mathrm{spec}}$. Hence the minimizing sequence $\{u_n\}$ cannot satisfy $\mathrm{dist}(u_n,\mathcal{M})\to 0$. As explained above, the proof is now completed.
    \end{proof}
    Therefore, Proposition \ref{prop:sc} indicates the proof of Theorem \ref{thmHLSsce} now consists in showing that $v_n\to 0$ strongly in $\dot{H}^s(\mathbb{R}^N)$ must in fact be the case.
    To do so, let us investigate how the components of $\mathfrak{L}(u_n)$ behave under the decomposition \eqref{defvnwc}. It is standard to check that the weak convergence implies
    \begin{align}\label{wcr}
    \|(-\Delta)^{\frac{s}{2}} u_n\|^2_{2}
    =\|(-\Delta)^{\frac{s}{2}} u_0\|^2_{2}
    +\|(-\Delta)^{\frac{s}{2}} v_n\|^2_{2}+o_n(1).
    \end{align}
    Finally, the following lemma describes how the distance $\mathrm{dist}(u_n,\mathcal{M})^2$ decomposes. Recall that by definition $\mathrm{\mathbf{m}}(u):=\sup_{v\in \mathcal{M}_1}(u,v^{2^*-1})^2$.
    \begin{lemma}\label{lemma:mun}
    Let $\{u_n\}\subset \dot{H}^s(\mathbb{R}^N)
    \setminus \mathcal{M}$ satisfy \eqref{defms} and \eqref{defvnwc}, then it holds that
    \begin{align}\label{mun}
    \mathrm{\mathbf{m}}(u_n)=\max\{\mathrm{\mathbf{m}}(u_0),
    \mathrm{\mathbf{m}}(v_n)\}+o_n(1).
    \end{align}
    In particular,
    \begin{align}\label{mund}
    \mathrm{dist}(u_n,\mathcal{M})^2
    & =\|(-\Delta)^{\frac{s}{2}} u_0\|^2_{2}
    +\|(-\Delta)^{\frac{s}{2}} v_n\|^2_{2}
    \nonumber\\
    &\quad -\mathcal{S}_\alpha \mathcal{C}_{\mathrm{HLS}}^{\frac{2^*}{ 2_{\alpha}^{\ast}}}\max\{\mathrm{\mathbf{m}}(u_0),
    \mathrm{\mathbf{m}}(v_n)\}+o_n(1).
    \end{align}
    \end{lemma}
    \begin{proof}
    By using \eqref{defsa} and \eqref{nne2}, this lemma directly follows from \cite[Lemma 4.2]{Ko25}.
    \end{proof}
    The next lemma serves as an important preparation for our main argument. Contrary to \eqref{wcr}, \eqref{bllnl} and \eqref{mun}, here the minimizing property of $\{u_n\}$ comes into work.
    \begin{lemma}\label{lemma:mu0c}
    Let $\{u_n\}\subset \dot{H}^s(\mathbb{R}^N)
    \setminus \mathcal{M}$ satisfy \eqref{defms} and \eqref{defvnwc}, if there is $c>0$ such that $\|(-\Delta)^{\frac{s}{2}}v_n\|_{2}\geq c$ when $n$ is sufficiently large, then $\lim_{n\to \infty}\mathrm{\mathbf{m}}(v_n)=
    \mathrm{\mathbf{m}}(u_0)$.
    \end{lemma}
    \begin{proof}
    Assume firstly that, up to extracting a subsequence, still labeled by $\{v_n\}$,
    \begin{align}\label{mu0cc}
    \lim_{n\to \infty}\mathrm{\mathbf{m}}(v_n)>
    \mathrm{\mathbf{m}}(u_0).
    \end{align}
    Note that \eqref{mu0cc} and \eqref{mi} imply
    \[
    0<\lim\limits_{n\to \infty}\mathrm{\mathbf{m}}(v_n)
    \leq \mathcal{C}_{\mathrm{HLS}}^{-\frac{2^*}{2_{\alpha}^{\ast}}}\lim\limits_{n\to \infty}\|v_n\|_\star^2,
    \]
    thus from \eqref{bllnl} we deduce that $\{\|v_n\|_\star\}$ is bounded away from zero and infinity for $n$ sufficiently large.
    Multiplying by a constant, we may equivalently consider
    \[
    \tilde{u}_n=\frac{v_n}{\|v_n\|_\star}
    +\frac{u_0}{\|v_n\|_\star}
    =: \tilde{v}_n+ \tilde{u}_{0,n}, \quad\mbox{with}\ \|\tilde{v}_n\|_\star=1.
    \]
    Then by \eqref{bllnl}, \eqref{wcr} and Lemma \ref{lemma:rd} we have
    {\footnotesize\begin{align*}
    \mathfrak{L}(\tilde{u}_n)
    & =
    \frac{\|(-\Delta)^{\frac{s}{2}}\tilde{u}_n\|_{2}^2
    -\mathcal{S}_{\alpha}\left(\int_{\mathbb{R}^N}(|x|^{-\alpha} \star |\tilde{u}_n|^{2_{\alpha}^{\ast}})|\tilde{u}_n|^{2_{\alpha}^{\ast}} \mathrm{d}x\right)^{\frac{1}{2_{\alpha}^{\ast}}}}
    {\mathrm{dist}(\tilde{u}_n,\mathcal{M})^2}
    \\
    & =  \frac{\|(-\Delta)^{\frac{s}{2}}\tilde{v}_n\|_{2}^2
    +
    \|(-\Delta)^{\frac{s}{2}}\tilde{u}_{0,n}\|_{2}^2
    -\mathcal{S}_\alpha
    \left(1+\|\tilde{u}_{0,n}\|^{2\cdot 2_{\alpha}^{\ast}}_\star\right)^{\frac{1}{2_{\alpha}^{\ast}}}}
    {\|(-\Delta)^{\frac{s}{2}}\tilde{v}_n\|_{2}^2
    +
    \|(-\Delta)^{\frac{s}{2}}\tilde{u}_{0,n}\|_{2}^2
    -\mathcal{S}_\alpha \mathcal{C}_{\mathrm{HLS}}^{\frac{2^*}{ 2_{\alpha}^{\ast}}}\mathrm{\mathbf{m}}(\tilde{u}_{n})}
    +o_n(1)
    \\
    & = \frac{\|(-\Delta)^{\frac{s}{2}}\tilde{v}_n\|_{2}^2
    -\mathcal{S}_\alpha+
    \|(-\Delta)^{\frac{s}{2}}\tilde{u}_{0,n}\|_{2}^2
    -\mathcal{S}_\alpha\left[
    \left(1+\|\tilde{u}_{0,n}\|^{2\cdot 2_{\alpha}^{\ast}}_\star\right)^{\frac{1}{2_{\alpha}^{\ast}}}-1\right]}
    {\|(-\Delta)^{\frac{s}{2}}\tilde{v}_n\|_{2}^2
    -\mathcal{S}_\alpha \mathcal{C}_{\mathrm{HLS}}^{\frac{2^*}{ 2_{\alpha}^{\ast}}}\mathrm{\mathbf{m}}(\tilde{u}_{n})
    +
    \|(-\Delta)^{\frac{s}{2}}\tilde{u}_{0,n}\|_{2}^2}
    +o_n(1),
    \end{align*}}\noindent
    due to the assumption \eqref{mu0cc} and Lemma \ref{lemma:mun} imply $\mathrm{\mathbf{m}}(\tilde{u}_{n})
    =\mathrm{\mathbf{m}}(\tilde{v}_{n})+o_n(1)$. Our goal is now to estimate the quotient using
    \cite[Lemma 2.4]{Ko25}.
    Suppose for the moment that $\tilde{v}_{n}\notin \mathcal{M}$ for $n$ sufficiently large. Then set
    \begin{footnotesize}\begin{align*}
    \bar{A}& := \lim_{n\to \infty}\|(-\Delta)^{\frac{s}{2}}\tilde{v}_n\|_{2}^2
    -\mathcal{S}_\alpha,\quad \bar{B}:=\lim_{n\to \infty}\left(
    \|(-\Delta)^{\frac{s}{2}}\tilde{v}_n\|_{2}^2- \mathcal{S}_\alpha \mathcal{C}_{\mathrm{HLS}}^{\frac{2^*}{2_{\alpha}^{\ast}}}
    \mathrm{\mathbf{m}}(\tilde{v}_{n})\right),
    \\
    \bar{C}& := \lim_{n\to \infty}
    \left\{\|(-\Delta)^{\frac{s}{2}}\tilde{u}_{0,n}\|_{2}^2
    -\mathcal{S}_\alpha\left[
    \left(1+\|\tilde{u}_{0,n}\|^{2\cdot 2_{\alpha}^{\ast}}_\star\right)^{\frac{1}{2_{\alpha}^{\ast}}}-1\right]
    \right\},\quad
    \bar{D}:=\lim_{n\to \infty}\|(-\Delta)^{\frac{s}{2}}\tilde{u}_{0,n}\|_{2}^2.
    \end{align*}\end{footnotesize}\noindent
    Notice that $\bar{A}, \bar{B}, \bar{C}, \bar{D}>0$ since we assume $\tilde{v}_{n}\notin \mathcal{M}$ for $n$ sufficiently large and $\|(-\Delta)^{\frac{s}{2}} \tilde{u}_{0,n}\|_2$ is bounded away from zero.
    Since
    \[
    c_{\mathrm{NS}}
    =\lim_{n\to \infty}\mathfrak{L}(u_n)
    =\lim_{n\to \infty}\mathfrak{L}(\tilde{u}_n)
    =\frac{\bar{A}+\bar{C}}{\bar{B}+\bar{D}},
    \]
    and
    \[
    \frac{\bar{A}}{\bar{B}}=\lim\limits_{n\to \infty}\mathfrak{L}(\tilde{v}_n)=\lim\limits_{n\to \infty}\mathfrak{L}(v_n)\geq c_{\mathrm{NS}},
    \]
    we must have $\bar{C}/\bar{D}\leq c_{\mathrm{NS}}$, then $\bar{A}/\bar{B}\geq \bar{C}/\bar{D}$. Now let $F_n$ be the scalar multiple of $\tilde{u}_{0,n}$ such that $\mathrm{\mathbf{m}}(F_{n})
    =\mathrm{\mathbf{m}}(\tilde{v}_{n})$, i.e., $F_n=c_n\tilde{u}_{0,n}$ where
    \[
    c_n^2=\frac{\mathrm{\mathbf{m}}(\tilde{v}_{n})}
    {\mathrm{\mathbf{m}}(\tilde{u}_{0,n})}
    =\frac{\mathrm{\mathbf{m}}(v_{n})}{\mathrm{\mathbf{m}}(u_0)}> 0.
    \]
    Then, as a consequence of \eqref{mu0cc}, we have $\lim_{n\to \infty}c_n^2>1$, thus
    \[
    \lim\limits_{n\to \infty}\|F_n\|_\star> \lim\limits_{n\to \infty}\|\tilde{u}_{0,n}\|_\star.
    \]
    By \cite[Lemma 2.3]{Ko25} which states that for any $q>2$,
    \begin{align}\label{Ko22-2l2.3}
    \mbox{the function}\ \eta\mapsto \frac{(1+\eta^q)^{\frac{2}{q}}-1}{\eta^2}\ \mbox{ is strictly increasing in}\ \eta\in(0,\infty),
    \end{align}
    so that
    {\footnotesize\begin{align*}
    \frac{\bar{C}}{\bar{D}}
    = 1-\lim_{n\to \infty}\frac{\mathcal{S}_\alpha\left[
    \left(1+\|\tilde{u}_{0,n}\|^{2\cdot 2_{\alpha}^{\ast}}_\star\right)^{\frac{1}{2_{\alpha}^{\ast}}}-1\right]
    }{S_{[\tilde{u}_{0,n}]}\|\tilde{u}_{0,n}\|^2_\star}
    > 1-\lim_{n\to \infty}\frac{\mathcal{S}_\alpha\left[
    \left(1+\|F_n\|^{2\cdot 2_{\alpha}^{\ast}}_\star\right)^{\frac{1}{2_{\alpha}^{\ast}}}-1\right]
    }{S_{[\tilde{u}_{0,n}]}\|F_n\|^2_\star}
    =:\frac{\bar{E}}{\bar{F}},
    \end{align*}}\noindent
    where
    \[
    S_{[\tilde{u}_{0,n}]}
    :=\frac{\|(-\Delta)^{\frac{s}{2}}\tilde{u}_{0,n}\|_{2}^2}
    {\|\tilde{u}_{0,n}\|^2_\star},
    \]
    and
    \begin{align*}
    \bar{E}:=\lim\limits_{n\to \infty}\left\{S_{[\tilde{u}_{0,n}]}\|F_n\|^2_\star
    -\mathcal{S}_\alpha\left[
    \left(1+\|F_n\|^{2\cdot 2_{\alpha}^{\ast}}_\star
    \right)^{\frac{1}{2_{\alpha}^{\ast}}}
    -1\right]\right\},
    \quad
    \bar{F}:=\lim\limits_{n\to \infty}S_{[\tilde{u}_{0,n}]}\|F_n\|^2_\star.
    \end{align*}
    From \eqref{mun} we have $\mathrm{\mathbf{m}}(F_n+\tilde{v}_n)=\max\{\mathrm{\mathbf{m}}(F_n),
    \mathrm{\mathbf{m}}(\tilde{v}_n)\}+o_n(1)
    =\mathrm{\mathbf{m}}(\tilde{v}_n)+o_n(1)$, then it is not difficult to verify that $\{F_n+\tilde{v}_n\}\subset \dot{H}^s(\mathbb{R}^N)
    \setminus \mathcal{M}$ for $n$ sufficiently large thanks to
    \begin{align*}
    \mathrm{dist}(F_n+\tilde{v}_n,\mathcal{M})^2
    & =\frac{\|(-\Delta)^{\frac{s}{2}}v_n\|_{2}^2
    +\|(-\Delta)^{\frac{s}{2}}u_0\|_{2}^2
    \left(\frac{\mathrm{\mathbf{m}}(v_{n})}
    {\mathrm{\mathbf{m}}(u_0)}\right)
    -\mathcal{S}_\alpha \mathcal{C}_{\mathrm{HLS}}^{\frac{2^*}{2_{\alpha}^{\ast}}}
    \mathrm{\mathbf{m}}(v_{n})+o_n(1)}
    {\|v_n\|^2_\star}
    \\
    & \geq \mathrm{dist}(\tilde{v}_n,\mathcal{M})^2,
    \end{align*}
    and
    \begin{align*}
    \lim\limits_{n\to \infty}\mathfrak{L}(F_n+\tilde{v}_n)
    =\frac{\bar{A}+\bar{E}}{\bar{B}+\bar{F}},
    \end{align*}
    thanks to $\|(-\Delta)^{\frac{s}{2}}F_n\|_{2}^2/\|F_n\|^2_\star
    =\|(-\Delta)^{\frac{s}{2}}\tilde{u}_{0,n}\|_{2}^2/\|\tilde{u}_{0,n}\|^2_\star$.
    Note that $\bar{D}\leq \bar{F}$, then since
    \[
    \frac{\bar{A}}{\bar{B}}\geq \frac{\bar{C}}{\bar{D}}>\frac{\bar{E}}{\bar{F}},
    \]
    from the simple algebraic inequality in \cite[Lemma 2.4]{Ko25} we obtain
    \begin{align*}
    c_{\mathrm{NS}}
    =\lim\limits_{n\to \infty}\mathfrak{L}(u_n)
    =\lim\limits_{n\to \infty}\mathfrak{L}(\tilde{u}_n)
    =\frac{\bar{A}+\bar{C}}{\bar{B}+\bar{D}}
    >\frac{\bar{A}+\bar{E}}{\bar{B}+\bar{F}}
    =\lim\limits_{n\to \infty}\mathfrak{L}(F_n+\tilde{v}_n).
    \end{align*}
    But this contradicts the definition of $c_{\mathrm{NS}}$. Hence \eqref{mu0cc} is impossible.

    If, on the other hand, $\tilde{v}_{n}\in \mathcal{M}$ along some subsequence, then $\bar{A}=\bar{B}=0$ in the above and we directly conclude a contradiction in the same way from $\bar{C}/\bar{D}
    >\bar{E}/\bar{F}$.

    The remaining case to treat is that where, up to a subsequence,
    \begin{align*}
    \mathrm{\mathbf{m}}(u_0)>\lim_{n\to \infty}\mathrm{\mathbf{m}}(v_n).
    \end{align*}
    But here one arrives at a contradiction in a similar fashion, with the roles of $u_0$ and $v_n$ reversed and considering
    \[
    \hat{u}_n=\frac{v_n}{\|u_0\|_\star}+\frac{u_0}{\|u_0\|_\star}
    =: \hat{v}_n+ \hat{u}_{0}, \quad\mbox{with}\ \|\hat{u}_{0}\|_\star=1.
    \]
    The fact that $\hat{D}:=\lim\limits_{n\to \infty}\|(-\Delta)^{\frac{s}{2}}\hat{v}_{n}\|_{2}^2
    =\lim\limits_{n\to \infty}\|(-\Delta)^{\frac{s}{2}}v_{n}\|_{2}^2/\|u_0\|_\star^2>0$ is guaranteed here by assumption. The rest of the proof is identical to the above.
    \end{proof}

    We are now ready to prove the existence of minimizers for $c_{\mathrm{NS}}$.

\begin{proof}[\rm\textbf{Proof of Theorem \ref{thmHLSsce}}]
    Let $\{u_n\}\in \dot{H}^s(\mathbb{R}^N)
    \setminus \mathcal{M}$ satisfy \eqref{defms} and \eqref{defvnwc}. Suppose for contradiction that $v_n=u_n-u_0$ does not converge strongly to zero in $\dot{H}^s(\mathbb{R}^N)$. Then, after passing to a subsequence, still labeled by $\{v_n\}$, then we have $\|(-\Delta)^{\frac{s}{2}}v_n\|_{2}\geq c$ for some $c>0$. Thus Lemma \ref{lemma:mu0c} indicates
    \begin{align}\label{muocp}
    \mathrm{\mathbf{m}}(v_n)=\mathrm{\mathbf{m}}(u_0)+o_n(1).
    \end{align}
    Suppose first that $\|v_n\|_\star\leq \|u_0\|_\star+o_n(1)$. As in the proof of Lemma \ref{lemma:mu0c}, let us consider
    \[
    \hat{u}_n=\frac{u_n}{\|u_0\|_\star}=\frac{v_n}{\|u_0\|_\star}+\frac{u_0}{\|u_0\|_\star}
    =: \hat{v}_n+ \hat{u}_0, \quad\mbox{with}\ \|\hat{u}_0\|_\star=1.
    \]
    Due to \eqref{muocp} and Lemma \ref{lemma:mun} we can write
    \begin{align*}
    \mathrm{dist}(\hat{u}_n,\mathcal{M})^2
    =\|(-\Delta)^{\frac{s}{2}}\hat{u}_0\|_{2}^2
    -\mathcal{S}_\alpha \mathcal{C}_{\mathrm{HLS}}^{\frac{2^*}{2_{\alpha}^{\ast}}}\mathrm{\mathbf{m}}(\hat{u}_0)
    +\|(-\Delta)^{\frac{s}{2}}\hat{v}_n\|_{2}^2
    +o_n(1).
    \end{align*}
    Together \eqref{bllnl} with \eqref{wcr} and Lemma \ref{lemma:rd}, we deduce that
    \begin{align*}
    c_{\mathrm{NS}}+o_n(1)
    =  \frac{\|(-\Delta)^{\frac{s}{2}}\hat{u}_0\|_{2}^2
    -\mathcal{S}_\alpha+\|(-\Delta)^{\frac{s}{2}}\hat{v}_{n}\|_{2}^2
    -\mathcal{S}_\alpha\left[
    \left(1+\|\hat{v}_{n}\|^{2\cdot 2_{\alpha}^{\ast}}_\star\right)^{\frac{1}{2_{\alpha}^{\ast}}}-1\right]}
    {\|(-\Delta)^{\frac{s}{2}}\hat{u}_0\|_{2}^2
    -\mathcal{S}_\alpha \mathcal{C}_{\mathrm{HLS}}^{\frac{2^*}{2_{\alpha}^{\ast}}}\mathrm{\mathbf{m}}(\hat{u}_0)
    +\|(-\Delta)^{\frac{s}{2}}\hat{v}_{n}\|_{2}^2}.
    \end{align*}
    Similar to the proof of Lemma \ref{lemma:mu0c}, by the definition of $c_{\mathrm{NS}}$ that
    \begin{align*}
    c_{\mathrm{NS}}\leq \mathfrak{L}(\hat{u}_0)
    = \frac{\|(-\Delta)^{\frac{s}{2}}\hat{u}_0\|_{2}^2-\mathcal{S}_\alpha}
    {\|(-\Delta)^{\frac{s}{2}}\hat{u}_0\|_{2}^2
    -\mathcal{S}_\alpha \mathcal{C}_{\mathrm{HLS}}^{\frac{2^*}{2_{\alpha}^{\ast}}}\mathrm{\mathbf{m}}(\hat{u}_0)},\quad \mbox{if}\ \hat{u}_0\not\in \mathcal{M},
    \end{align*}
    and
    \begin{align*}
    c_{\mathrm{NS}}+o_n(1)
    = \frac{\|(-\Delta)^{\frac{s}{2}}\hat{v}_n\|_{2}^2
    -\mathcal{S}_\alpha\left[
    \left(1+\|\hat{v}_{n}\|^{2\cdot 2_{\alpha}^{\ast}}_\star\right)^{\frac{1}{2_{\alpha}^{\ast}}}-1\right]}
    {\|(-\Delta)^{\frac{s}{2}}\hat{v}_n\|_{2}^2},\quad \mbox{if}\ \hat{u}_0\in \mathcal{M}.
    \end{align*}
    Anyway,
    \begin{align*}
    c_{\mathrm{NS}}+o_n(1)
    &\geq \frac{\|(-\Delta)^{\frac{s}{2}}\hat{v}_n\|_{2}^2
    -\mathcal{S}_\alpha\left[
    \left(1+\|\hat{v}_{n}\|^{2\cdot 2_{\alpha}^{\ast}}_\star\right)^{\frac{1}{2_{\alpha}^{\ast}}}-1\right]}
    {\|(-\Delta)^{\frac{s}{2}}\hat{v}_n\|_{2}^2}
    \\&=1-\frac{\mathcal{S}_\alpha\left[
    \left(1+\|\hat{v}_{n}\|^{2\cdot 2_{\alpha}^{\ast}}_\star\right)^{\frac{1}{2_{\alpha}^{\ast}}}-1\right]
    }{S_{[\hat{v}_{n}]}\|\hat{v}_n\|^2_\star},
    \end{align*}
    thanks to \eqref{muocp} implies $\{\|\hat{v}_n\|_\star\}$ is bounded away from zero for $n$ sufficiently large, where $S_{[\hat{v}_{n}]}
    =\|(-\Delta)^{\frac{s}{2}}\hat{v}_n\|_{2}^2/\|\hat{v}_{n}\|^2_\star$.
    Note that the assumption $\|v_n\|_\star\leq \|u_0\|_\star+o_n(1)$ implies $\|\hat{v}_n\|_\star\leq 1+o_n(1)$, then from
    \eqref{Ko22-2l2.3} we must have
    \begin{align*}
    c_{\mathrm{NS}}
    \geq 1-\frac{\mathcal{S}_\alpha\left(
    2^{\frac{1}{2_{\alpha}^{\ast}}}-1\right)
    }{S_{[\hat{v}_{n}]}}+o_n(1).
    \end{align*}
    Since $c_{\mathrm{NS}}< 2-2^{\frac{1}{2_{\alpha}^{\ast}}}$ with strict inequality, then we find, for $n$ sufficiently large, that
    \begin{align}\label{tfeer}
    1-\frac{\mathcal{S}_\alpha\left(
    2^{\frac{1}{2_{\alpha}^{\ast}}}-1\right)
    }{S_{[\hat{v}_{n}]}}<2-2^{\frac{1}{2_{\alpha}^{\ast}}},
    \end{align}
    which is equivalent to $S_{[\hat{v}_{n}]}<\mathcal{S}_\alpha$. But this contradicts the definition of $\mathcal{S}_\alpha$.

    If we assume instead the reverse inequality $\|u_0\|_\star\leq \|v_n\|_\star +o_n(1)$, we can obtain a contradiction by arguing in exactly the same way with the roles of $u_0$ and $v_n$ reversed, by taking
    \[
    \tilde{u}_n=\frac{u_n}{\|v_n\|_\star}=\frac{v_n}{\|v_n\|_\star}+\frac{u_0}{\|v_n\|_\star}
    =: \tilde{v}_n+ \tilde{u}_{0,n}, \quad\mbox{with}\ \|\tilde{v}_n\|_\star=1.
    \]
    In fact, due to \eqref{muocp} and Lemma \ref{lemma:mun} we can write \begin{align*}
    \mathrm{dist}(\tilde{u}_n,\mathcal{M})^2
    =\|(-\Delta)^{\frac{s}{2}}\tilde{v}_n\|_{2}^2
    -\mathcal{S}_\alpha \mathcal{C}_{\mathrm{HLS}}^{\frac{2^*}{2_{\alpha}^{\ast}}}\mathrm{\mathbf{m}}(\tilde{v}_n)
    +\|(-\Delta)^{\frac{s}{2}}\tilde{u}_{0,n}\|_{2}^2
    +o_n(1).
    \end{align*}
    We always have
    \begin{align*}
    c_{\mathrm{NS}}+o_n(1)
    & \geq 1-\frac{\mathcal{S}_\alpha\left[
    \left(1+\|\tilde{u}_{0,n}\|^{2\cdot 2_{\alpha}^{\ast}}_\star\right)^{\frac{1}{2_{\alpha}^{\ast}}}-1\right]
    }{S_{[\tilde{u}_{0,n}]}\|\tilde{u}_{0,n}\|^2_\star}
    \\
    & \geq 1-\frac{\mathcal{S}_\alpha\left(
    2^{\frac{1}{2_{\alpha}^{\ast}}}-1\right)
    }{S_{[\tilde{u}_{0,n}]}},
    \end{align*}
    for $n$ sufficiently large, thanks to $\|\tilde{u}_{0,n}\|_\star\leq 1+o_n(1)$ and \eqref{Ko22-2l2.3}. Then we can also deduce $S_{[\tilde{u}_{0,n}]}<\mathcal{S}_\alpha$ which leads to a contradiction.

    Thus we have show that $v_n$ must converge strongly to zero in $\dot{H}^s(\mathbb{R}^N)$. By Proposition \ref{prop:sc}, the proof of Theorem \ref{thmHLSsce} is now completed.
\end{proof}
\noindent{\bfseries Acknowledgements.}
\noindent The author would like to thank Professor Shengbing Deng for his guidance.
The author also thanks the Tianyuan Mathematics Research Center in Kunming for its hospitality at the workshop ``Functional inequalities, their stability and related PDEs" in October 2026.

\medskip

\noindent{\bfseries Funding.}
\noindent The research has been supported by National Natural Science Foundation of China (No. 12601186) and the Scientific Research Startup Fund of Chengdu University of Technology (No.~10912-KYQD2026-11811).

\medskip

\noindent{\bfseries Data availability.}
\noindent No data was used for the research described in the article.

\medskip
\noindent{\bfseries Statements and Declarations.}
\noindent The author declares that he has no conflict of interest.

\end{document}